\pdfoutput=1
\documentclass[11pt,a4paper,twoside]{article}
\usepackage{amsfonts,amsmath,amssymb}
\usepackage{theorem}
\usepackage{cite}
\usepackage{indentfirst}
\usepackage{graphicx}
\graphicspath{{./}{../}}

\usepackage[T2A,T1]{fontenc}
\usepackage[utf8]{inputenc}
\usepackage[russian,english]{babel}

\newif\ifsubmission\submissiontrue

\theorembodyfont{\sl}
\newtheorem{theorem}{Theorem}[section]
\newtheorem{lemma}[theorem]{Lemma}
\newtheorem{corollary}[theorem]{Corollary}
\newtheorem{proposition}[theorem]{Proposition}
\newtheorem{remark}[theorem]{Remark}

\numberwithin{equation}{section}

\usepackage{calc}
\numberwithin{theorem}{section}

\makeatletter
\renewenvironment{thebibliography}[1]
 {\section*{\centerline{\rm\bfseries References}}%
 \@mkboth{\MakeUppercase\refname}{\MakeUppercase\refname}%
 \list{\@biblabel{\@arabic\c@enumiv}}%
 {\settowidth\labelwidth{\@biblabel{#1}}%
 \leftmargin\labelwidth
 \advance\leftmargin\labelsep
 \@openbib@code
  \usecounter{enumiv}%
  \let\p@enumiv\@empty
  \renewcommand\theenumiv{\@arabic\c@enumiv}}%
  \sloppy
  \clubpenalty4000
  \@clubpenalty \clubpenalty
  \widowpenalty4000%
  \sfcode`\.\@m
  \setlength{\itemsep}{-0.13cm}}
  {\def\@noitemerr
  {\@latex@warning{Empty 'thebibliography' environment}}%
 \endlist}
\renewcommand{\@biblabel}[1]{#1.}
\makeatother \hfuzz=0.5pt \tolerance=500

\makeatletter\def\@lbibitem[#1]#2{\@bibitem{#2}}\makeatother
\makeatletter\def\@lbibitem[#1]#2{\@bibitem{#2}}\makeatother
\begin{document}
\begin{center}
\textbf{Order-optimal recovery of derivatives on the half-line from noisy function values in Sobolev--Laguerre classes}
\end{center}

\vspace*{6mm} \centerline{\textsc {S.\,G.\,Solodky $\!\!{}^{\dag}$, Y.\,A.\,Volynets $\!\!{}^{\ddag}$}}

\vspace*{5mm}
\centerline{$\!\!{}^{\dag}\!\!$ Institute of Mathematics, National Academy of Sciences of Ukraine, Kyiv}
\centerline{$\!\!{}^{\ddag}\!\!$ National University of Kyiv-Mohyla Academy, Kyiv, Ukraine}

\vspace*{8mm}
\begin{abstract}
\begin{center}
\parbox{\dimexpr\textwidth-24mm}{\small
We consider the problem of recovering, in the uniform norm with weight \(e^{-t/2}\), the derivative \(f^{(r)}\) of a function \(f(t),\, 0<t<\infty,\) from the unit ball \(F_\mu\) of the Sobolev--Laguerre class \(W_{2}^\mu\) (with Laguerre parameter \(\alpha=0\)) from the values of \(f\) at no more than \(n\) points of the half-line, given with absolute error at most \(\delta\).
For integers \(\mu\ge1\) and \(0\le r\le\mu-1\) (for \(r=0\) the function itself is recovered) we prove that the minimal worst-case error \(E_{n,\mu,r}(\delta)\) on this ball satisfies, for all \(n\ge1\) and \(\delta\ge0\),
\[
c\min\{1,n^{-\mu}+\delta^{(\mu-r-1/2)/(\mu-1/2)}\}\le E_{n,\mu,r}(\delta)\le
C\min\{1,n^{-\mu}+\delta^{(\mu-r-1/2)/(\mu-1/2)}\}
\]
with constants \(c,C>0\) depending only on \(\mu\) and \(r\).
The upper bound is attained by a linear nonadaptive algorithm based on local interpolation on a nonuniform grid that depends on \(n\) and \(\delta\). The lower bound holds for all deterministic adaptive algorithms and remains valid for observations of arbitrary linear functionals \(\lambda\) with \(|\lambda(f)|\le\sup_{t>0}|f(t)|\). This establishes that function values
are order-optimal among all such functionals, which include the Fourier--Laguerre coefficients.
We find the information complexity and the algorithmic complexity of the problem, that is, the smallest amount of input information and
the smallest number of operations, in the standard model of computation of information-based complexity with precomputation allowed, for which the error does not exceed \(K\delta^{(\mu-r-1/2)/(\mu-1/2)}\) with a fixed sufficiently large constant \(K\).
Moreover, for small \(\delta\) both complexities are of order \(\delta^{-(\mu-r-1/2)/(\mu(\mu-1/2))}\).
}
\end{center}
\end{abstract}

\section{Introduction}

The accuracy with which a derivative can be recovered from finitely many noisy function values depends on the smoothness of the class, on the geometry of the domain and on the norm of the space in which the error is measured. For Sobolev--Laguerre classes on the half-line, the error of local interpolation differs from one part of the half-line to another. Near zero the weighted estimates of the derivatives (Lemma~\ref{lem:regularity}) contain the factor \(t^{j},\, j\ge 1\), which vanishes at \(t=0\), and therefore give weaker control of the derivatives. For large \(t\) the functions of the class and their derivatives of order \(r\), multiplied by the weight \(e^{-t/2}\), are small (Lemma~\ref{lem:tail}). It is therefore enough to place the observations on a bounded interval, whose right endpoint has to be matched to the step of the grid. In this paper both circumstances are taken into account, in the choice of the observation points as well as in the error bound for an arbitrary admissible algorithm.

The main result, Theorem~\ref{thm:main}, gives the order of the minimal worst-case error (the minimax error) as a function of two parameters: the number of observations \(n\) and their absolute error \(\delta\). For \(0\le r\le\mu-1\) the term depending on \(n\) is of order \(n^{-\mu}\) and does not depend on the order \(r\) of the derivative. By contrast, the exponent
$
q=(\mu-r-1/2)/(\mu-1/2)
$
of \(\delta\) decreases as \(r\) grows.

\emph{Idea of the lower bound} (Section~6). The exponent \(\mu\) describes the decay of the Fourier--Laguerre coefficients, and for smooth compactly supported functions the norm of \(W_{2}^\mu\) is expressed through \(\mathcal L^\mu\), where \(\mathcal L\) is the second-order Laguerre differential operator (Lemma~\ref{lem:graph-norm}). The difference between the exponents of \(n\) and of \(\delta\) can be seen from functions of two kinds built from one smooth function \(\phi\) supported in \((0,1)\). The first kind consists of \(n+1\) translates of \(\phi\) to disjoint intervals \([x,x+1]\) inside \([n+1,3n+2]\), multiplied by a number of order \(e^{x/2}x^{-\mu}\); with this factor the norm in \(W_{2}^\mu\) is at most one (Section~6.1). From \(n\) values at least one of these functions cannot be distinguished from zero, so the error of any algorithm is at least the norm of the \(r\)th derivative of this function. A translation does not shrink the support, and the norms in \(Y\) (the weighted uniform norm defined in Section~2) of the function itself and of its \(r\)th derivative are, for every \(r\), of the same order \(n^{-\mu}\). The function of the second kind, \(a\phi(t/h)\), \(0<h\le1\), is concentrated near zero on an interval of length \(h\), and its values do not exceed \(\delta\). Its norm in \(W_{2}^\mu\) is \(O(\delta h^{1/2-\mu})\), like the Sobolev norm of order \(\mu\) in \(L_{2}\), whereas its \(r\)th derivative is of order \(\delta h^{-r}\). Choosing \(h\) of order \(\delta^{1/(\mu-1/2)}\) gives the bound \(\delta^{q}\), and here it is the factor \(h^{-r}\) that depends on \(r\).

\emph{Idea of the upper bound} (Section~5). On bounded intervals at a positive distance from zero the class is embedded in \(H^{2\mu}\) (this follows from Lemma~\ref{lem:regularity}), that is, functions of the class \(F_\mu\) have \(2\mu\) square-integrable derivatives there. Near zero the weight \(t^{j}e^{-t}\), \(1\le j\le2\mu\), of Lemma~\ref{lem:regularity} vanishes, so the cells of the grid are narrower there: their width grows from the width \(h_{0}\) of the leftmost cell (Section~5.1) to order one at the point \(R\), to the right of which the approximation is zero. For exact data \(R\) is of order \(n\), and the order \(n^{-\mu}\) is determined by the need to cover the half-line up to this distance. The number of cells is determined by the part of the grid where their width is of order one, and there the order of the interpolation error does not depend on \(r\) (Lemma~\ref{lem:interpolation}). Hence there are \(O(n)\) cells for every \(r\) (Proposition~\ref{prop:upper}).

That an adaptive choice of points does not improve the order is not specific to this problem. For the recovery of a linear operator, when the graphs of the information maps are convex and centrally symmetric, adaptive methods reduce the minimal error by at most a factor of two compared with nonadaptive ones. For exact information this fact goes back to~\cite[Theorem~2]{b34}, \cite[Ch.~2, \S~7]{b35} (see also~\cite[Proposition~1, pp.~1377--1378]{b36}); for noisy information it was proved in~\cite[Corollary~2.6]{b25}, \cite[Theorem~2, p.~166]{b19}. This general principle compares the errors of adaptive and nonadaptive algorithms that observe the same number of functionals of the same kind with the same error. It says nothing about how the minimal error itself depends on \(n\) and \(\delta\),
so the order in Theorem~\ref{thm:main} does not follow from it. In Section~6 the lower bounds for adaptive algorithms are obtained directly, by considering the points that the algorithm chooses when all the values received are zero (Lemma~\ref{lem:zero-transcript}). An explicit grid on which the upper bound is attained is constructed in Section~5.

In Section~5.4 we find the information complexity: for \(0<\delta\le1\) and a sufficiently large constant \(K\), the smallest number of values for which \(E_{n,\mu,r}(\delta)\le K\delta^{q}\) is of order \(\delta^{-q/\mu}\) (Corollary~\ref{cor:info}). For numerical differentiation from noisy Fourier coefficients, information complexity was studied earlier in~\cite{b1} (functions on the half-line, Fourier--Laguerre coefficients; see Remark~\ref{rem:b1}), \cite{b39} (functions on the interval \([-1,1]\), Fourier--Chebyshev coefficients) and~\cite{b41} (functions on the real line, Fourier--Hermite coefficients), and the minimal radius of Galerkin information in~\cite{b40} (periodic functions of several variables). In Section~5.5, in the model of computation of~\cite[Ch.~5]{b26}, \cite[Section~2.9]{b25}, where operations on numbers and on elements of \(Y\) have unit cost and precomputation is allowed, we prove that the algorithmic complexity for the same error \(K\delta^{q}\) and sufficiently small $\delta$ is of order \(\delta^{-q/\mu}\) (Theorem~\ref{thm:alg}). The upper bound is given by a program that implements the algorithm \(A_{n,\delta}\) of Section~5.1 and whose operations are counted with the help of Lemma~\ref{lem:cost}; the lower bound holds because each of the necessary values, whose number is of order \(\delta^{-q/\mu}\), must be used in at least one operation.

The main features of the closest known results are compared in Table~\ref{tab:hypotheses}. The closest work in terms of the function class and the error norm is~\cite{b1}. The class \(W_{s}^\mu\) in~\cite{b1} is the unit ball in the norm \(\bigl(\sum_{k\ge0}\underline{k}^{\,\mu s}|c_{k}|^{s}\bigr)^{1/s}\), \(1\le s<\infty\) (for \(s=\infty\), in the norm \(\sup_{k\ge0}\underline{k}^{\,\mu}|c_{k}|\)), where \(\underline{k}=\max\{1,k\}\) and \(c_{k}\) are the Fourier coefficients with respect to the system of Laguerre polynomials orthonormal with weight \(t^{\alpha}e^{-t}\); for \(\alpha=0\) these are the coefficients \(c_{k}\) of Section~2. For \(\alpha=0\), \(s=2\) the ball \(W_{s}^\mu\) of~\cite{b1} coincides with \(F_\mu\), and the error norm with the norm of \(Y\), but the input data
there are Fourier--Laguerre coefficients with noise bounded in \(\ell_{p}\), \(1\le p\le\infty\).
Noisy spectral information is also used in~\cite{b10,b11,b12}. Recovery of a function from its Fourier--Hermite coefficients with noise bounded in~\(\ell_{p}\) on weighted Wiener classes on the real line was studied in~\cite{b42,b43}, and recovery of its derivative in~\cite{b41}.
In~\cite{b21} the whole function is regarded as noisy: discrete information is taken from \(f^\delta\) with \(\|f-f^\delta\|_{H}\le\delta\) in the norm of a Hilbert space \(H\), and not from individual values with independent errors.

\begin{table}[htbp]
\caption{Closest results (each row keeps the notation of the work cited)}\label{tab:hypotheses}
\small
\begin{center}
\begin{tabular}{|p{1.9cm}|p{3.6cm}|p{3.4cm}|p{4.7cm}|}
\hline
Work & Data & Recovered quantity, error norm & Class, domain\\
\hline
\cite{b1} & Fourier--Laguerre coefficients, noise bounded in \(\ell_{p}\) & \(f^{(r)}\), \(r\ge1\); for \(\alpha=0\), the norm of \(Y\) & unit ball \(W_{s}^\mu\) with parameter \(\alpha\ge0\) on \((0,\infty)\); for \(\alpha=0\), \(s=2\), the class \(F_\mu\)\\
\hline
\cite{b21} & discrete information from \(f^\delta\), \(\|f-f^\delta\|_{H}\le\delta\) & \(Af\), where \(A\) is an unbounded operator; the norm of \(H\) and, for \(H=L_{2}(Q)\), \(Q\subset\mathbb R^{d}\), also \(L_{\tilde q}\), \(2\le\tilde q\le\infty\) & unit ball of a Hilbert space \(W\subset H\)\\
\hline
\cite{b13,b14} & exact values & the function itself, weighted \(L_{\tilde q}\) norm & weighted Sobolev classes on \(\mathbb R\) and \(\mathbb R^d\), Freud-type weights with a factor \(e^{-a|x_i|^\lambda}\) in each coordinate, \(a>0\), \(\lambda>1\)\\
\hline
\cite{b20} & exact values of the function and its derivatives & the function itself, \(\varrho\)-weighted \(L_{\tilde q}\) norm & bounded \(\psi\)-weighted norm of the highest derivative; \(\psi\) and \(\varrho/\psi\) are nonincreasing, \(\varrho/\psi\in L_{1/a_{1}}\) with an exponent \(a_{1}\) depending on the smoothness and the norms; \([0,\infty)\)\\
\hline
\cite{b17,b18} & exact values & the function itself, uniform norm & unit ball of a Hilbert space with bounded reproducing kernel\\
\hline
\cite{b32,b33} & exact values: at the zeros of the Laguerre polynomial of degree \(m\) and at the point \(4m\)~\cite{b32}; at the zeros of anti-Gauss Laguerre polynomials, truncated interpolation~\cite{b33} & the function itself, uniform norm with weight \(x^{\gamma}e^{-x/2}\); in~\cite{b32} also derivatives, with an additional power factor in the weight & on the half-line, \(uf\) and \(u\varphi^\rho f^{(\rho)}\) are bounded, where \(u(x)=x^\gamma e^{-x/2}\), \(\varphi(x)=\sqrt{x}\)\\
\hline
\cite{b31} & exact values, quadrature & the integral \(\int_{0}^{\infty}fw\), \(w=x^{\alpha}e^{-x}\), \(\alpha>-1\) & unit ball \(W^{\rho}_{1,w_{\rho}}(\mathbb R_{+})\): \(L_{1}\) norms with weight \(w_{\rho}=x^{\alpha+\rho/2}e^{-x}\) of the derivatives of order \(\le\rho\); the minimal error is between \(n^{-3\rho/4}\) and \(n^{-\rho/2}\) in order\\
\hline
Theorem~\ref{thm:main} & \(n\) values of \(f\) with error at most \(\delta\) & \(f^{(r)}\), the norm of \(Y\) & \(F_\mu\) on \((0,\infty)\)\\
\hline
\end{tabular}
\end{center}
\end{table}

Recovery of derivatives from exact values on a bounded domain was studied in~\cite{b2,b8}. In~\cite{b13} a function of mixed smoothness with a Freud-type weight is recovered from exact values. The definition of the weight also admits an algebraic factor. In~\cite{b14} proofs are given for the real line, and the multivariate results are stated in~\S\,5. A related doubly weighted problem on the half-line is considered in~\cite{b20}, but there the function itself is approximated and the class is defined by a weighted norm of the highest derivative. These results serve as reference points for information consisting of function values; the present problem combines a derivative, a Sobolev--Laguerre class, the half-line and deterministic data errors. For Laguerre weights on the half-line, bounds in terms of function values at nodes were obtained in~\cite{b31} for weighted integration on a class with an \(L_{1}\) norm (in the univariate case with smoothness \(\rho\), order \(n^{-\rho/2}\) from above and \(n^{-3\rho/4}\) from below; the exact order was not found) and in~\cite{b32,b33} for recovery of the function itself by Lagrange interpolation in the uniform norm with weight \(x^{\gamma}e^{-x/2}\): in~\cite{b32} at the zeros of the Laguerre polynomial of degree \(m\) and the additional point \(4m\), in~\cite{b33} by truncated interpolation at the zeros of anti-Gauss Laguerre polynomials. For \(\gamma=0\) this weight coincides with the weight in the norm of \(Y\). In~\cite[Corollary~3.7]{b32} the approximation of derivatives of order \(r\) is also considered; for them the weight contains the additional factor \(x^{r/2}\), that is, it equals \(x^{\gamma+r/2}e^{-x/2}\). Both works differ from the present problem in that their data are exact, the nodes are prescribed, and the class is defined by weighted conditions on the function itself and its derivative of order \(\rho\) rather than by the decay of the Fourier--Laguerre coefficients.

Bal\'azs and Kilgore~\cite[Theorem~3.1]{b37} estimated the error of approximating the first derivative on the half-line from exact function values in terms of the best weighted polynomial approximation of its derivative. Their result admits the weight \(e^{-t/2}\).

For the unit ball of a Hilbert space with bounded reproducing kernel, the linear sampling widths for exact function values in the uniform norm are compared with the Gelfand widths in~\cite{b17,b18}. In~\cite{b17} the polynomial order of decay of the Gelfand widths is transferred to linear algorithms based on function values. In~\cite{b18}, for the linear sampling width \(g_{m}^{\rm lin}\) with \(m\) values and the Gelfand width \(\sigma_{k}\), the following inequality is proved:
\[
g_{m}^{\rm lin}\le\frac{m+1}{m-k+1}\,\sigma_{k},\qquad m\ge k.
\]
In these works the function itself is recovered from exact values.
In the present paper, for the ball of the Sobolev--Laguerre class, we obtain upper and lower bounds of the same order for the error of recovering \(f^{(r)}\) in terms of the number of values of \(f\) and the admissible error of each value.
In the case \(r=0\), \(\delta=0\) the upper bound \(n^{-\mu}\) of Theorem~\ref{thm:main} also follows from the known results
\cite[Theorem~2.9(i), Corollary~2.12]{b22}, \cite[Theorem~1.1]{b18}, \cite{b17} together with local interpolation near zero.
In this special case the matching lower bound is obtained by a standard argument with functions supported on disjoint intervals (Section~6.1). For recovery of the function itself from noisy values the additive law is known: on an interval \([a,b]\), for the class \(H_\omega\) of functions whose modulus of continuity does not exceed \(\omega\), the best error bound in the uniform norm equals \(\delta+\omega((b-a)/(2n))\) \cite[corollary to Theorem~3]{b3}, and for the unit ball of a space of functions of smoothness \(\rho\) on the cube \([0,1]^s\) with \(\delta\le1\) the minimal error in the same norm is of order \(n^{-\rho/s}+\delta\) \cite[Lemmas~2.15, 2.21 and~2.22]{b25}. The main content of Theorem~\ref{thm:main} remains the case \(r\ge1\), that is, recovery of a derivative from function values, to which the transfer in~\cite{b17,b18} does not extend; the term \(\delta^{q}\) caused by the data errors, and the joint law \(n^{-\mu}+\delta^{q}\) (in~\cite{b17,b18} the data are exact); an explicit grid on which the upper bound is attained; and a lower bound that takes the data errors into account and holds for all adaptive algorithms.

Optimal recovery from noisy values at fixed points was studied in~\cite{b3}, and the general theory of recovery of operators in~\cite{b4,b7}. Moduli of continuity of differentiation, that is, suprema of the norm of the derivative over those functions of a class that have norm at most \(\delta\), were studied on weighted Sobolev classes in~\cite{b5,b6}; the lower bound \(\delta^{q}\) in Section~6.2 rests on the same principle. Recovery of derivatives on the half-line from a function known approximately in \(L_{2}\) is considered in~\cite{b9}, and approximation of differentiation by bounded operators in~\cite{b15}. In the latter settings the information about the function is not restricted to finitely many noisy function values.

The data in this paper are ordinary values \(f(x_{i})\), each with absolute error not exceeding the same number \(\delta\). The nodes may be chosen on the whole half-line, and \(\mu,r,\delta\) are known to the algorithm. In Section~\ref{lin:sec}, instead of function values, the algorithm observes with the same error \(\delta\) the values of linear functionals bounded by the uniform norm (among them function values and Fourier--Laguerre coefficients). The order of the minimal error for this whole class of functionals is the same (Theorem~\ref{lin:thm}), that is, function values are order-optimal among these functionals as well. The other results, except for Remark~\ref{rem:derivative-values}, where different data are considered, refer to the information model described above.
In Section~\ref{sec:numerics} the algorithm \(A_{n,\delta}\) is tested numerically on the problem of recovering an impulse response from a quantized step response.

\section{Definitions and the main theorem}

All functions in this paper are real-valued; \(\mathbb N=\{1,2,\ldots\}\) and \({\mathbb N}_0=\mathbb N\cup\{0\}\).
We denote differentiation by \(D=d/dt\) and write \(f^{(j)}=D^{j}f\).

For an integer \(\alpha\ge0\) let \(L_{m}^{(\alpha)}\), \(m\ge0\), be the generalized Laguerre polynomials in the classical normalization~\cite[\S\,5.1]{b16}:
\begin{equation}  \label{ReprLag}
L_{m}^{(\alpha)}(t)=\sum_{k=0}^{m}\binom{m+\alpha}{m-k}\frac{(-t)^{k}}{k!}.
\end{equation}
The superscript \((\alpha)\) of \(L\) always denotes the parameter and not the order of a derivative. Derivatives of Laguerre polynomials are written with \(D\). The polynomials (\ref{ReprLag}) are orthogonal with weight \(t^{\alpha}e^{-t}\)~\cite[(5.1.1)]{b16}:
\[
\int_{0}^\infty L_{m}^{(\alpha)}(t)L_{l}^{(\alpha)}(t)t^{\alpha}e^{-t}\,dt
=\frac{(m+\alpha)!}{m!}\,\delta_{ml},
\]
where \(\delta_{ml}\) is the Kronecker delta.

Let \(L_{k}=L_{k}^{(0)}\), \(k\ge0\). Denote by \(L_{2}(e^{-t}dt)\) the space of measurable functions \(u\) on \((0,\infty)\) with finite norm \(\|u\|_{L_{2}(e^{-t}dt)}=\langle u,u\rangle^{1/2}\), where
\[
\langle u,v\rangle=\int_{0}^\infty u(t)v(t)e^{-t}\,dt.
\]
The polynomials \(L_{k}\) form an orthonormal basis of this space~\cite[Theorem~5.7.1]{b16}. Hence every \(f\in L_{2}(e^{-t}dt)\) has a Fourier--Laguerre expansion
\[
f=\sum_{k\ge0}c_{k}L_{k},\qquad c_{k}=\langle f,L_{k}\rangle,
\]
which converges in \(L_{2}(e^{-t}dt)\). We denote its partial sums by \(S_{N}f=\sum_{k=0}^{N}c_{k}L_{k}\).

Fix integers \(\mu\ge1\) and \(0\le r\le\mu-1\). By \(W_{2}^\mu\) we mean the Hilbert space
of functions \(f\in L_{2}(e^{-t}dt)\) with finite norm
\begin{equation*}
\|f\|_{W_{2}^\mu}=\Bigl(\sum_{k\ge0}\underline{k}^{\,2\mu}|c_{k}|^{2}\Bigr)^{1/2},
\qquad \underline{k}=\max\{1,k\}.
\end{equation*}
Let \(F_\mu=\{f\in W_{2}^\mu:\|f\|_{W_{2}^\mu}\le1\}\) be its unit ball. The derivatives \(f^{(j)}\), \(j\le2\mu\), of a function \(f\in W_{2}^\mu\) are understood in the weak sense on \((0,\infty)\). By Lemma~\ref{lem:regularity} the function \(f\) coincides almost everywhere on \((0,\infty)\) with a function that has on \((0,\infty)\) continuous derivatives up to order \(2\mu-1\). The values of \(f\) and of its derivatives at points \(t>0\) are understood as the values of this function and of its derivatives.

We recover \(Sf=f^{(r)}\), $r=0,1,\ldots,\mu-1$. The error is measured in the space \(Y\) of measurable functions \(g\)
on \((0,\infty)\) with finite norm
\begin{equation*}
\|g\|_{Y}=\operatorname*{ess\,sup}_{t>0}|g(t)|e^{-t/2}. 
\end{equation*}
Functions that coincide almost everywhere are identified. By Lemma~\ref{lem:boundedness}, \(f^{(r)}\in Y\) for \(f\in W_{2}^\mu\)
if $0\le r\le \mu-1$.

We now describe the set \(\mathcal A_{n}\) of admissible algorithms. A deterministic adaptive algorithm \(A\in\mathcal A_{n}\) with at most \(n\) observations is defined by
\begin{itemize}
\item a point \(x_{1}>0\) and node selection maps \(\psi_{i}:\mathbb R^{i-1}\to(0,\infty)\), \(i=2,\ldots,n\);
\item a stopping rule, that is, maps \(\tau_{i}:\mathbb R^{i}\to\{0,1\}\), \(i=1,\ldots,n-1\);
\item output maps \(\Phi_{m}:\mathbb R^{m}\to Y\), \(m=1,\ldots,n\).
\end{itemize}
For a function \(f\in W_{2}^\mu\) and errors \(\eta_{1},\ldots,\eta_{n}\in\mathbb R\), \(|\eta_{i}|\le\delta\), the algorithm receives the observations
\[
y_{i}=f(x_{i})+\eta_{i},\qquad x_{i}=\psi_{i}(y_{1},\ldots,y_{i-1}),\quad i\ge2.
\]
It stops after the \(m\)th observation, where \(m\) is the smallest \(i<n\) with \(\tau_{i}(y_{1},\ldots,y_{i})=1\); if there is no such \(i\), then \(m=n\). The output is \(\Phi_{m}(y_{1},\ldots,y_{m})\in Y\). The maps \(\psi_{i}\) allow the next observation point $x_i$ to be chosen depending on the values $y_j$, $j\le i-1$, already received, and the stopping rule allows the number of observations to be determined from the data. This is what makes the algorithm adaptive. If all \(\psi_{i}\) are constant and \(\tau_{i}\equiv0\), then the nodes \(x_{1},\ldots,x_{n}\) are fixed in advance and the algorithm is nonadaptive. No conditions of linearity, continuity or measurability are imposed on \(\psi_{i}\), \(\tau_{i}\), \(\Phi_{m}\). Define
\begin{equation}\label{eq:radius}
\begin{split}
e(A;F_\mu,\delta)&=
\sup_{f\in F_\mu}\sup_{\substack{\eta_{i}\in\mathbb R\\|\eta_{i}|\le\delta}}
\|f^{(r)}-\Phi_{m}(y_{1},\ldots,y_{m})\|_{Y},\\
E_{n,\mu,r}(\delta)&=\inf_{A\in\mathcal A_{n}} e(A;F_\mu,\delta).
\end{split}
\end{equation}
The points \(x_{i}\), the observations \(y_{i}\) and the number \(m\) in the second supremum are determined by the algorithm from \(f\) and \(\eta_{1},\ldots,\eta_{n}\) as described above.

In what follows
\begin{equation}   \label{param}
d=\mu-r-\tfrac12>0,\qquad \varkappa=2\mu-r-\tfrac12=\mu+d,
\qquad q=\frac{d}{\mu-1/2}.
\end{equation}
For nonnegative quantities \(X\) and \(Z\) the notation \(X\lesssim Z\) (or \(Z\gtrsim X\), or \(X=O(Z)\)) means that \(X\le cZ\) with a constant \(c>0\), and the words ``\(X\) is of order \(Z\)'' (or ``\(X\) of order \(Z\)'') mean that \(X=O(Z)\) and \(Z=O(X)\). The constants in \(\lesssim,\gtrsim,O(\cdot)\) and the constant \(C\), which may differ from one occurrence to another, depend only on \(\mu,r\) and on the fixed nodes and auxiliary functions chosen depending on these parameters (the reference nodes \(\xi_{i}\) of Section~4 and the functions \(\phi\) of Section~6).

\begin{theorem}\label{thm:main}
Let \(\mu\ge1\) and \(0\le r\le\mu-1\) be integers. There exist constants \(c,C>0\) depending only on \((\mu,r)\) such that for all
\(n\ge1\) and \(\delta\ge0\)
\begin{equation}\label{eq:main}
c\min\{1,n^{-\mu}+\delta^{q}\}
\le E_{n,\mu,r}(\delta)
\le C\min\{1,n^{-\mu}+\delta^{q}\}.
\end{equation}
The upper bound is attained by the algorithm \(A_{n,\delta}\) of Section~5.1, which recovers the derivative by local Lagrange interpolation and uses at most \(n\) observations of function values. The algorithm is deterministic, linear and nonadaptive. In the operation count of Section~5.5 (Lemma~\ref{lem:cost}) the grid and the nodes are constructed in \(O(n)\) operations. From the data received, the coefficients of the polynomials are computed in \(O(n)\) operations, after which computing the value at one point requires at most \(\log_{2}n+c_{3}\) operations (\(c_{3}\) is the constant of Lemma~\ref{lem:cost}). The lower bound holds for all algorithms \(A\in\mathcal A_{n}\) in the definition~\eqref{eq:radius}.
\end{theorem}

Theorem \ref{thm:main} is proved in Sections~5 and~6: the upper bound in~\eqref{eq:main} and its attainment by a linear nonadaptive algorithm are proved in Proposition~\ref{prop:upper}, and the lower bound is the subject of Sections~6.1 and~6.2, which rely on Lemmas~\ref{lem:graph-norm} and~\ref{lem:zero-transcript}. In Section~\ref{lin:sec} we show that the same order holds for observations of linear functionals bounded by the uniform norm (Theorem~\ref{lin:thm}).

The information complexity \(n_{\min}\) of the problem, that is, the smallest number of values for which the unimprovable order of accuracy \(\delta^{q}\) is attained, is defined in~\eqref{eq:nmin} and computed in Corollary~\ref{cor:info}: for \(0<\delta\le1\) and \(K\ge K_{0}\) in~\eqref{eq:nmin}, where \(K_{0}\) is the constant of that corollary, the quantity \(n_{\min}(\delta)\) is of order \(\delta^{-q/\mu}\) with constants depending on \(\mu\), \(r\) and \(K\).

\section{Weighted estimates}

This section collects the properties of the class \(W_{2}^\mu\) on which the upper bound of Theorem~\ref{thm:main} and the very formulation of the problem rest: weighted identities for the derivatives and local regularity (Lemma~\ref{lem:regularity}; the only part of it used in the lower bound is that function values are well defined and linear), boundedness of the operator \(S\) (Lemma~\ref{lem:boundedness}), and smallness, for large \(t\), of the \(r\)th derivatives of functions of the class multiplied by \(e^{-t/2}\) (Lemma~\ref{lem:tail}).
The last property allows us in Section~5 to set the approximation equal to zero to the right of the point \(R\) and to place no cells there.

The notation \([a,b]\Subset(0,\infty)\) means that \(0<a<b<\infty\). For such an interval, \(H^{2\mu}(a,b)\) denotes the Sobolev space of functions \(u\) on \((a,b)\) that have weak derivatives up to order \(2\mu\) inclusive in \(L_{2}(a,b)\), with norm
\[
\|u\|_{H^{2\mu}(a,b)}=\Bigl(\sum_{j=0}^{2\mu}\|u^{(j)}\|_{L_{2}(a,b)}^{2}\Bigr)^{1/2} < \infty .
\]
By \(C^{2\mu-1}[a,b]\) we denote the space of functions that are \(2\mu-1\) times continuously differentiable on \([a,b]\), with norm \(\max_{0\le j\le2\mu-1}\max_{t\in[a,b]}|u^{(j)}(t)|\). The embedding \(H^{2\mu}(a,b)\hookrightarrow C^{2\mu-1}[a,b]\) is understood in the usual sense of the Sobolev embedding theorem: every function in \(H^{2\mu}(a,b)\) coincides almost everywhere with a function in \(C^{2\mu-1}[a,b]\), and its norm in \(C^{2\mu-1}[a,b]\) is bounded by its norm in \(H^{2\mu}(a,b)\) with a constant depending only on \(a,b,\mu\). The notation \(W_{2}^\mu\hookrightarrow H^{2\mu}(a,b)\) means that the restriction to \((a,b)\) of a function \(f\in W_{2}^\mu\) belongs to \(H^{2\mu}(a,b)\) and \(\|f\|_{H^{2\mu}(a,b)}\le C(a,b,\mu)\|f\|_{W_{2}^\mu}\).

\begin{lemma}\label{lem:regularity}
For \(f\in W_{2}^\mu\) and an integer \(0\le j\le2\mu\),
\begin{equation}\label{eq:weighted-identity}
\int_{0}^\infty |f^{(j)}(t)|^{2}t^{j}e^{-t}\,dt
=\sum_{k\ge j}\frac{k!}{(k-j)!}|c_{k}|^{2}
\le\|f\|_{W_{2}^\mu}^{2}.
\end{equation}
On every \([a,b]\Subset(0,\infty)\) there are continuous embeddings
\begin{equation}\label{eq:local-regularity}
W_{2}^\mu\hookrightarrow H^{2\mu}(a,b)\hookrightarrow C^{2\mu-1}[a,b].
\end{equation}
\end{lemma}

\noindent\textit{Proof.}
For the Laguerre parameter \(\alpha=0\) and \(m=2\mu\) the space \(W_{2}^\mu\) coincides with the space
\(W_{2,\rho}^{m}\) of~\cite{b27} for Laguerre polynomials (weight \(\rho(t)=e^{-t/2}\)).
By~\cite[Lemma~2]{b27} the functions \(f,f',\ldots,f^{(2\mu-1)}\) are absolutely continuous on every interval \([a,b]\Subset(0,\infty)\),
and the weak derivatives \(f^{(j)}\), \(j\le2\mu\), belong to \(L_{2}(t^{j}e^{-t}dt)\). For \(j=0\) the equality in~\eqref{eq:weighted-identity} is Parseval's identity for \(f\). For \(1\le j\le2\mu\) it follows from~\cite[Lemma~1]{b27}
that the Fourier coefficients of \(f^{(j)}\) with respect to the system of Laguerre polynomials \(\bigl((k-j)!/k!\bigr)^{1/2}L_{k-j}^{(j)}\), \(k\ge j\), orthonormal with weight \(t^{j}e^{-t}\), equal \(\bigl(k!/(k-j)!\bigr)^{1/2}c_{k}\) up to sign,
and Parseval's identity in \(L_{2}(t^{j}e^{-t}dt)\) gives the equality in~\eqref{eq:weighted-identity}.

The inequality in~\eqref{eq:weighted-identity} follows by termwise comparison: for \(k\ge j\), since \(j\le2\mu\) and \(\underline{k}\ge1\),
\[
\frac{k!}{(k-j)!}=k(k-1)\cdots(k-j+1)\le\underline{k}^{\,j}\le\underline{k}^{\,2\mu}.
\]
On an interval \([a,b]\Subset(0,\infty)\) the weight is bounded below: \(t^{j}e^{-t}\ge a^{j}e^{-b}>0\). Therefore, by~\eqref{eq:weighted-identity},
\[
\|f^{(j)}\|_{L_{2}(a,b)}^{2}\le a^{-j}e^{b}\int_{0}^\infty|f^{(j)}(t)|^{2}t^{j}e^{-t}\,dt\le a^{-j}e^{b}\|f\|_{W_{2}^\mu}^{2},\qquad j\le2\mu,
\]
and summation over \(j\le2\mu\) gives \(\|f\|_{H^{2\mu}(a,b)}\le C(a,b,\mu)\|f\|_{W_{2}^\mu}\). The second embedding in~\eqref{eq:local-regularity} is the Sobolev embedding theorem (see, e.g., \cite[Theorem~A.5.2]{b44}).\hfill\(\square\)

\begin{lemma}\label{lem:boundedness}
For \(0\le r\le\mu-1\) the operator \(S:W_{2}^\mu\to Y\), \(Sf=f^{(r)}\), is bounded.
\end{lemma}

\noindent\textit{Proof.}
By~\cite[22.14.13]{b24} (where the Laguerre polynomials are normalized as in~\cite[\S\,5.1]{b16}), for an integer \(\alpha\ge0\) and \(t\ge0\) we have \(e^{-t/2}|L_{m}^{(\alpha)}(t)|\le\Gamma(m+\alpha+1)/(m!\,\Gamma(\alpha+1))=\binom{m+\alpha}{m}\). The formula \(DL_{m}^{(\alpha)}=-L_{m-1}^{(\alpha+1)}\)~\cite[(5.1.14)]{b16} implies that \(D^{r}L_{k}=(-1)^{r}L_{k-r}^{(r)}\) for \(k\ge r\) and \(D^{r}L_{k}=0\) for \(k<r\). Hence, with \(m=k-r\) and \(\alpha=r\),
\[
e^{-t/2}|D^{r}L_{k}(t)|\le\binom{k}{k-r}=\binom{k}{r}\le\underline{k}^{\,r},\qquad k\ge r.
\]
For the partial sums \(S_{N}f\) of the Fourier--Laguerre series (Section~2) put
\[
u_{N}(t)=e^{-t/2}D^{r}S_{N}f(t),\qquad t>0.
\]
By the Cauchy--Schwarz inequality, for all \(0\le M<N\),
\begin{equation}\label{eq:SN-cauchy}
\sup_{t>0}|u_{N}(t)-u_{M}(t)|
\le\sum_{k=M+1}^{N}|c_{k}|\underline{k}^{\,r}
\le\|f\|_{W_{2}^\mu}
\Bigl(\sum_{k>M}\underline{k}^{\,2r-2\mu}\Bigr)^{1/2},
\end{equation}
and similarly
\begin{equation}\label{eq:SN-bound}
\sup_{t>0}|u_{N}(t)|
\le\sum_{k=r}^{N}|c_{k}|\underline{k}^{\,r}
\le C_{0}\|f\|_{W_{2}^\mu},\qquad
C_{0}=\Bigl(\sum_{k\ge r}\underline{k}^{\,2r-2\mu}\Bigr)^{1/2}.
\end{equation}
The series in \(C_{0}\) converges because \(2\mu-2r\ge2\) for \(r\le\mu-1\). Hence the right-hand side of~\eqref{eq:SN-cauchy} tends to zero as \(M\to\infty\), and by the Cauchy criterion the functions \(u_{N}\) converge uniformly on \((0,\infty)\) to some function \(u\). The bound~\eqref{eq:SN-bound} does not depend on \(N\), so
\begin{equation}\label{eq:u-bound}
\sup_{t>0}|u(t)|\le C_{0}\|f\|_{W_{2}^\mu}.
\end{equation}
It remains to find the function \(u\) explicitly. Since \(\|f-S_{N}f\|_{W_{2}^\mu}^{2}=\sum_{k>N}\underline{k}^{\,2\mu}|c_{k}|^{2}\to0\), it follows from~\eqref{eq:local-regularity} that \(D^{r}S_{N}f\to f^{(r)}\) uniformly on every \([a,b]\Subset(0,\infty)\). Thus, for each \(t>0\), the sequence \(u_{N}(t)\) converges to \(e^{-t/2}f^{(r)}(t)\). But it also converges to \(u(t)\), so \(u(t)=e^{-t/2}f^{(r)}(t)\) for all \(t>0\), and~\eqref{eq:u-bound} gives \(\|f^{(r)}\|_{Y}\le C_{0}\|f\|_{W_{2}^\mu}\).\hfill\(\square\)

\begin{lemma}\label{lem:tail}
For all \(R\ge1\) and \(f\in W_{2}^\mu\), if $0\le r\le \mu-1$, then
\begin{equation*}
\sup_{t\ge R}|f^{(r)}(t)|e^{-t/2}\lesssim R^{-\mu}\|f\|_{W_{2}^\mu}.
\end{equation*}
\end{lemma}

\noindent\textit{Proof.}
Let \(M=2\mu-r\), \(w(s)=s^\mu e^{-s/2}f^{(2\mu)}(s)\), and let \(\|\cdot\|_{2}\) be the norm of \(L_{2}(0,\infty)\).
By~\eqref{eq:weighted-identity} with \(j=2\mu\) we have \(\|w\|_{2}\le\|f\|_{W_{2}^\mu}\).
By Lemma~\ref{lem:regularity} the derivative \(f^{(2\mu-1)}\) is absolutely continuous on every interval \([a,b]\Subset(0,\infty)\).
Therefore, for \(t\ge1\), Taylor's formula for \(f^{(r)}\) at the point \(1\) with the remainder in integral form holds:
\begin{equation}   \label{Teyl}
f^{(r)}(t)=\sum_{i=0}^{M-1}\frac{f^{(r+i)}(1)}{i!}(t-1)^{i}
+\frac{1}{(M-1)!}\int_{1}^{t}(t-s)^{M-1}f^{(2\mu)}(s)\,ds,
\end{equation}
because \(r+M=2\mu\). By~\eqref{eq:local-regularity} on the interval \([1/2,2]\) the coefficients satisfy \(|f^{(r+i)}(1)|\lesssim\|f\|_{W_{2}^\mu}\), \(0\le i\le M-1\). Hence the polynomial on the right-hand side of (\ref{Teyl}), multiplied by \(e^{-t/2}\), does not exceed \(Ct^{M-1}e^{-t/2}\|f\|_{W_{2}^\mu}\le Ct^{-\mu}\|f\|_{W_{2}^\mu}\). For the remainder the Cauchy--Schwarz inequality gives
\[
\left(e^{-t/2}\int_{1}^{t}(t-s)^{M-1}|f^{(2\mu)}(s)|\,ds\right)^{2}
\le\|w\|_{2}^{2}\int_{1}^{t}e^{-(t-s)}(t-s)^{2M-2}s^{-2\mu}\,ds.
\]
We estimate the last integral for \(t\ge2\) by splitting it at the point \(t/2\). On \([1,t/2]\) we have \(t-s\ge t/2\), so \(e^{-(t-s)}\le e^{-t/2}\); moreover, \((t-s)^{2M-2}\le t^{2M-2}\) and \(s^{-2\mu}\le1\). Since the length of the interval is less than \(t\), this part does not exceed
\[
t^{2M-1}e^{-t/2}\le C t^{-2\mu},
\]
where \(C=\sup_{t\ge1}t^{2M-1+2\mu}e^{-t/2}<\infty\). On \([t/2,t]\) we have \(s\ge t/2\), so \(s^{-2\mu}\le2^{2\mu}t^{-2\mu}\), and after the substitution \(v=t-s\) this part does not exceed
\[
2^{2\mu}t^{-2\mu}\int_{0}^{\infty}e^{-v}v^{2M-2}\,dv=2^{2\mu}(2M-2)!\,t^{-2\mu}.
\]
Thus, for \(t\ge2\), the whole integral does not exceed \(Ct^{-2\mu}\), and the remainder in Taylor's formula, multiplied by \(e^{-t/2}\), does not exceed \(Ct^{-\mu}\|w\|_{2}\le Ct^{-\mu}\|f\|_{W_{2}^\mu}\). Together with the bound for the Taylor polynomial this gives
\[
|f^{(r)}(t)|e^{-t/2}\le Ct^{-\mu}\|f\|_{W_{2}^\mu},\qquad t\ge2.
\]
For \(1\le t\le2\), by~\eqref{eq:local-regularity} on the interval \([1/2,2]\), we have \(|f^{(r)}(t)|\le C\|f\|_{W_{2}^\mu}\le 2^{\mu}C t^{-\mu}\|f\|_{W_{2}^\mu}\). Consequently, \(|f^{(r)}(t)|e^{-t/2}\le Ct^{-\mu}\|f\|_{W_{2}^\mu}\) for all \(t\ge1\), and for \(t\ge R\ge1\) the right-hand side does not exceed \(CR^{-\mu}\|f\|_{W_{2}^\mu}\).\hfill\(\square\)

\section{Local interpolation}

In this section we estimate the interpolation error on one cell \([a,a+h]\) in terms of its position and length (Lemma~\ref{lem:interpolation}). These estimates are used in Section~5 to choose the widths of the grid cells.

On the interval \([0,1]\) fix \(2\mu\) reference nodes \(0<\xi_{1}<\cdots<\xi_{2\mu}\le1\) that depend only on \(\mu\). As reference nodes one can take the zeros of the Chebyshev polynomial of degree \(2\mu\) transferred to \([0,1]\):
\begin{equation}\label{eq:cheb-nodes}
\xi_{i}=\frac12\Bigl(1-\cos\frac{(2i-1)\pi}{4\mu}\Bigr),\qquad i=1,\ldots,2\mu.
\end{equation}
The Lagrange basis polynomials for these nodes,
\[
\ell_{i}(u)=\prod_{k\ne i}\frac{u-\xi_{k}}{\xi_{i}-\xi_{k}},\qquad i=1,\ldots,2\mu,\qquad u\in [0,1],
\]
have degree \(2\mu-1\) and satisfy \(\ell_{i}(\xi_{k})=\delta_{ik}\). Put
\[
\Lambda_{r}=\sum_{i=1}^{2\mu}\max_{u\in[0,1]}|\ell_{i}^{(r)}(u)|;
\]
this quantity depends only on \(\mu\), \(r\) and the nodes \(\xi_{i}\).
For an interval \(I=[a,a+h]\) with \(a\ge0\), \(0<h\le1\), the nodes \(a+h\xi_{i}\) lie in \(I\) and are positive.
Denote by \(P_{I}f\) the polynomial of degree at most \(2\mu-1\) that interpolates \(f\) at these nodes:
\[
P_{I}f(t)=\sum_{i=1}^{2\mu}f(a+h\xi_{i})\,\ell_{i}\Bigl(\frac{t-a}{h}\Bigr),\qquad t\in I.
\]
The interpolation polynomial of degree at most \(2\mu-1\) at \(2\mu\) nodes is unique, so \(P_{I}Q=Q\) for every polynomial \(Q\) of degree at most \(2\mu-1\). By the chain rule, for any numbers \(z_{1},\ldots,z_{2\mu}\),
\[
\frac{d^{r}}{dt^{r}}\sum_{i=1}^{2\mu}z_{i}\,\ell_{i}\Bigl(\frac{t-a}{h}\Bigr)
=h^{-r}\sum_{i=1}^{2\mu}z_{i}\,\ell_{i}^{(r)}\Bigl(\frac{t-a}{h}\Bigr),
\]
and for \(t\in I\) the argument \((t-a)/h\) lies in \([0,1]\). Therefore
\begin{equation}\label{eq:lagrange-scaling}
\sup_{t\in I}\Bigl|\frac{d^{r}}{dt^{r}}\sum_{i=1}^{2\mu}z_{i}\,\ell_{i}\Bigl(\frac{t-a}{h}\Bigr)\Bigr|
\le\Lambda_{r}h^{-r}\max_{i}|z_{i}|.
\end{equation}

\begin{lemma}\label{lem:interpolation}
Let \(f\in W_{2}^\mu\), \(0\le r\le\mu-1\), \(I=[a,a+h]\), \(a\ge0\), \(0<h\le1\). Then
\begin{equation}\label{eq:interpolation}
\sup_{t\in I,\,t>0}|(f-P_{I}f)^{(r)}(t)|e^{-t/2}
\lesssim h^{\varkappa}\max\{a,h\}^{-\mu}\|f\|_{W_{2}^\mu} ,
\end{equation}
where $\varkappa$ is defined in (\ref{param}).
For the polynomial \(N_{I}(t)=\sum_{i}\eta_{i}\ell_{i}((t-a)/h)\) that interpolates the errors \(\eta_{i}\) at the nodes \(a+h\xi_{i}\) we have
\begin{equation}\label{eq:interpolation-noise}
\|N_{I}^{(r)}\|_{L_\infty(I)}\lesssim h^{-r}\max_{i}|\eta_{i}|,
\end{equation}
where \(\|u\|_{L_\infty(I)}=\sup_{t\in I}|u(t)|\).
In particular, for \(a=0\) the right-hand side of~\eqref{eq:interpolation} equals \(Ch^{d}\|f\|_{W_{2}^\mu}\), and for \(a\ge h\) it equals \(Ch^{\varkappa}a^{-\mu}\|f\|_{W_{2}^\mu}\).
\end{lemma}

\noindent\textit{Proof.}
Let \(b=a+h\), and let
\[
Q(t)=\sum_{i=0}^{2\mu-1}\frac{f^{(i)}(b)}{i!}(t-b)^{i}
\]
be the Taylor polynomial of \(f\) of degree \(2\mu-1\) at the point \(b\). Put
\[
\Omega=\|u^\mu e^{-u/2}f^{(2\mu)}\|_{L_{2}(I)}\le\|f\|_{W_{2}^\mu} ,
\]
where the inequality follows from~\eqref{eq:weighted-identity} with \(j=2\mu\).
The derivative \(f^{(2\mu-1)}\) is absolutely continuous on \([t,b]\) for \(t>0\) (Lemma~\ref{lem:regularity}). Hence for \(j\in\{0,r\}\) and \(t\in I\), \(t>0\), Taylor's formula with the remainder in integral form holds:
\[
(f-Q)^{(j)}(t)=\frac{1}{(2\mu-1-j)!}\int_{b}^{t}(t-u)^{2\mu-1-j}f^{(2\mu)}(u)\,du.
\]
Write \(f^{(2\mu)}(u)=u^{-\mu}e^{u/2}\cdot u^\mu e^{-u/2}f^{(2\mu)}(u)\). Since \([t,b]\subset I\), the Cauchy--Schwarz inequality gives
\[
|(f-Q)^{(j)}(t)|\le\frac{\Omega}{(2\mu-1-j)!}\left(\int_{t}^{b}(u-t)^{4\mu-2-2j}u^{-2\mu}e^{u}\,du\right)^{1/2}.
\]
Multiply both sides by \(e^{-t/2}\) and bring this factor under the root:
\[
e^{-t/2}\left(\int_{t}^{b}(u-t)^{4\mu-2-2j}u^{-2\mu}e^{u}\,du\right)^{1/2}
=\left(\int_{t}^{b}(u-t)^{4\mu-2-2j}u^{-2\mu}e^{u-t}\,du\right)^{1/2}.
\]
Hence, using the bounds \(0\le u-t\le\min\{u,h\}\) and \(e^{u-t}\le e^{h}\le e\) for \(t\le u\le b\), we obtain
\[
\begin{split}
|(f-Q)^{(j)}(t)|e^{-t/2}
&\lesssim \Omega\left(\int_{t}^{b}(u-t)^{4\mu-2-2j}u^{-2\mu}e^{u-t}\,du\right)^{1/2}\\
&\lesssim \Omega\left(\int_{a}^{a+h}\min\{u,h\}^{4\mu-2-2j}u^{-2\mu}\,du\right)^{1/2}.
\end{split}
\]
If \(a\ge h\), the last integral does not exceed
\(h^{4\mu-1-2j}a^{-2\mu}\).
If \(a<h\), we split it at the point \(h\): both parts are bounded by \(Ch^{2\mu-1-2j}\), because \(2\mu-2-2j\ge0\).
Consequently,
\begin{equation}   \label{est1}
\sup_{t\in I,\,t>0}|(f-Q)^{(j)}(t)|e^{-t/2}
\lesssim h^{2\mu-j-1/2}\max\{a,h\}^{-\mu}\Omega.
\end{equation}
Since \(P_{I}Q=Q\), we have
\[
P_{I}f-Q=P_{I}(f-Q)=\sum_{i=1}^{2\mu}(f-Q)(t_{i})\,\ell_{i}\Bigl(\frac{t-a}{h}\Bigr),\qquad t_{i}=a+h\xi_{i}.
\]
For \(t,t_{i}\in I\) we have \(|t-t_{i}|\le h\le1\), and therefore \(e^{-t/2}\le e^{1/2}e^{-t_{i}/2}\).
The differentiation formula from which~\eqref{eq:lagrange-scaling} was obtained, with \(z_{i}=(f-Q)(t_{i})\),
together with this inequality gives
\[
\sup_{t\in I}|(P_{I}f-Q)^{(r)}(t)|e^{-t/2}
\le e^{1/2}\Lambda_{r}h^{-r}\max_{i}\{|f(t_{i})-Q(t_{i})|e^{-t_{i}/2}\}.
\]
By the estimate (\ref{est1}) with \(j=0\) this yields
\begin{equation}   \label{est2}
\sup_{t\in I}|(P_{I}f-Q)^{(r)}(t)|e^{-t/2}
\le Ch^{-r}h^{2\mu-1/2}\max\{a,h\}^{-\mu}\Omega=Ch^{\varkappa}\max\{a,h\}^{-\mu}\Omega.
\end{equation}
Adding the estimates (\ref{est1}) with \(j=r\) and (\ref{est2}) and taking into account that
\(f-P_{I}f=(f-Q)-(P_{I}f-Q)\), \(h^{2\mu-r-1/2}=h^{\varkappa}\) and \(\Omega\le\|f\|_{W_{2}^\mu}\),
we obtain (\ref{eq:interpolation}).
The estimate~\eqref{eq:interpolation-noise} is~\eqref{eq:lagrange-scaling} with \(z_{i}=\eta_{i}\).\hfill\(\square\)

\section{The algorithm and the upper bound}\label{sec:upper}

In this section we describe the algorithm that realizes the upper bound of Theorem~\ref{thm:main} (Sections~5.1--5.2) and show where balancing takes place in the construction (Section~5.3). We also find the information complexity of the problem (Section~5.4), count the arithmetic operations of the algorithm and find the algorithmic complexity of the problem (Section~5.5). Sections~5.4 and~5.5 also use the lower bound of Section~6 and Lemma~\ref{lem:n-term}.

\subsection{The algorithm}

Let \(\ell_{1},\ldots,\ell_{2\mu}\) be the Lagrange basis on the reference nodes \(0<\xi_{1}<\cdots<\xi_{2\mu}\le1\) of Section~4,
and let \(\ell_{i}^{(r)}\) be their \(r\)th derivatives. Put
\begin{equation}\label{eq:Cstar}
C_*=2\mu\Bigl(2+\frac{\varkappa}{d}\,2^{\mu/\varkappa}\Bigr).
\end{equation}
This constant depends only on \((\mu,r)\) and is at least one.

\medskip
\noindent\textbf{Algorithm \(A_{n,\delta}\).}
\begin{enumerate}
\item \emph{Input:} integers \(\mu\ge1\), \(0\le r\le\mu-1\), \(n\ge1\) and a number \(\delta\ge0\).
\item \emph{The auxiliary parameters $\varkappa, d, q$} are given by (\ref{param}).
\item \emph{Accuracy parameter.} Compute
\begin{equation}\label{eq:E-choice}
\varepsilon=C_*^{\mu}n^{-\mu}+\delta^{q}.
\end{equation}
If \(\varepsilon>1\), the algorithm makes no observations and returns the function identically equal to zero. Steps~4--7 are carried out for \(\varepsilon\le1\).
\item \emph{Scales.} Compute the width \(h_{0}\) of the leftmost cell, the right boundary \(R\) and the step-size function \(h\):
\[
h_{0}=\varepsilon^{1/d},\qquad R=\varepsilon^{-1/\mu},\qquad h(x)=\varepsilon^{1/\varkappa}x^{\mu/\varkappa},\quad x>0.
\]
The scales are chosen so that the contribution of each source of error is at most of order \(\varepsilon\): the bound of Lemma~\ref{lem:interpolation} on each cell and the bound of Lemma~\ref{lem:tail} to the right of \(R\) equal \(\varepsilon\) up to a constant, and the contribution of the data errors is at most \(C\delta h_{0}^{-r}\le C\varepsilon\) (see the proof of Proposition~\ref{prop:upper} and Remark~\ref{rem:balance}). Moreover, \(h(h_{0})=h_{0}\) and \(h(R)=1\).
\item \emph{Grid.} Set \(x_{0}=0\), \(x_{1}=h_{0}\) and
\[
x_{j+1}=x_{j}+h(x_{j}),\qquad j\ge1,
\]
up to the first index
\[
J=\min\{j\ge1:x_{j}\ge R\}.
\]
The cells are the intervals \(I_{j}=[x_{j},x_{j+1}]\) of length \(h_{j}=x_{j+1}-x_{j}\), \(0\le j\le J-1\). The length of the leftmost cell \(I_{0}=[0,h_{0}]\) is \(h_{0}\).
\item \emph{Nodes and observations.} In each cell \(I_{j}\) take \(2\mu\) nodes
\[
x_{j,i}=x_{j}+h_{j}\xi_{i},\qquad i=1,\ldots,2\mu,
\]
and obtain \(2\mu J\) observations
\[
y_{j,i}=f(x_{j,i})+\eta_{j,i},\qquad|\eta_{j,i}|\le\delta.
\]
\item \emph{Approximate derivative.} For \(t\in(0,R]\) let \(j\) be the index for which \(t\in(x_{j},x_{j+1}]\). Then
\begin{equation}\label{eq:output}
(A_{n,\delta}y)(t)=h_{j}^{-r}\sum_{i=1}^{2\mu}y_{j,i}\,\ell_{i}^{(r)}\Bigl(\frac{t-x_{j}}{h_{j}}\Bigr),
\end{equation}
and for \(t>R\) set \((A_{n,\delta}y)(t)=0\).
\end{enumerate}

The right-hand side of~\eqref{eq:output} is the \(r\)th derivative of the polynomial of degree at most \(2\mu-1\) that interpolates the data \(y_{j,1},\ldots,y_{j,2\mu}\) at the nodes of the cell \(I_{j}\); for zero errors it is \((P_{I_{j}}f)^{(r)}(t)\). Inside each cell the approximate derivative is continuous. At a node \(x_{j}\) common to two adjacent cells, and at the point \(R\), it may have a jump, since the adjacent polynomials are built from different data. This is admissible: the elements of \(Y\) are measurable functions, functions that coincide almost everywhere are identified, and the norm \(\|\cdot\|_{Y}\) is an essential supremum, which is not affected by values at finitely many points. The approximate derivative is a bounded piecewise polynomial function on \((0,R]\) that vanishes to the right of \(R\), so it belongs to \(Y\).

For exact data, grids on the half-line such that a certain power of the weight function of the problem has the same integral between any two adjacent nodes were constructed in~\cite[\S\,3]{b20}. Here the cell widths are chosen according to the bound of Lemma~\ref{lem:interpolation}, the number of observations and the data error.

The nodes are positive because \(\xi_{1}>0\). The last cell \(I_{J-1}\) may extend beyond the point \(R\). Its nodes to the right of \(R\) are admissible, since the model allows nodes on the whole half-line. All nodes are computed from \((n,\delta,\mu,r)\) before the data are received, and the approximate derivative depends linearly on the data vector \(y\). Hence the algorithm \(A_{n,\delta}\) is nonadaptive and linear. For an arbitrary \(\varepsilon\in(0,1]\) denote by \(A_{\varepsilon}\) the algorithm defined by Steps~4--7 with this \(\varepsilon\). Then \(A_{n,\delta}=A_{\varepsilon}\) for \(\varepsilon\) from~\eqref{eq:E-choice} if \(\varepsilon\le1\).

As an element of the set \(\mathcal A_{n}\) of Section~2, the algorithm \(A_{n,\delta}\) is defined as follows: \(\tau_{i}\equiv0\), the \(2\mu J\le n\) grid nodes are supplemented by \(n-2\mu J\) arbitrary fixed points at which the values are not used in the output, and \(\Phi_{n}\) is given by~\eqref{eq:output}. In the case \(\varepsilon>1\) take any \(n\) fixed points and \(\Phi_{n}\equiv0\). The inequality \(2\mu J\le n\) for \(\varepsilon\le1\) is verified in Step~4 of the proof of Proposition~\ref{prop:upper}. This algorithm is linear and nonadaptive and has the same error.

\subsection{The upper bound}

\begin{proposition}\label{prop:upper}
There exists a constant \(C>0\) depending only on \((\mu,r)\) such that for all \(n\ge1\) and \(\delta\ge0\) the algorithm \(A_{n,\delta}\) uses at most \(n\) function values, is linear and nonadaptive, and
\begin{equation}\label{eq:prop-upper}
e(A_{n,\delta};F_\mu,\delta)\le C\min\{1,n^{-\mu}+\delta^{q}\}.
\end{equation}
In particular, the upper bound in~\eqref{eq:main} holds.
\end{proposition}

\noindent\textit{Proof.}
Linearity and nonadaptivity were noted above. First let \(\varepsilon\in(0,1]\) be arbitrary.

\emph{Step 1: geometry of the grid.} The function \(h\) is increasing, and the function
\[
\frac{h(x)}{x}=\varepsilon^{1/\varkappa}x^{\mu/\varkappa-1}
\]
is decreasing because \(\mu<\varkappa\). Moreover,
\[
h(h_{0})=\varepsilon^{1/\varkappa}\varepsilon^{\mu/(d\varkappa)}=\varepsilon^{(d+\mu)/(d\varkappa)}=\varepsilon^{1/d}=h_{0},
\qquad
h(R)=\varepsilon^{1/\varkappa}\varepsilon^{-1/\varkappa}=1.
\]
The sequence \(x_{j}\) is increasing, \(x_{j}\ge h_{0}\) for \(j\ge1\), and hence \(x_{j+1}-x_{j}\ge h(h_{0})=h_{0}\) for \(j\ge1\). Consequently, \(x_{j}\to\infty\) and the index \(J\) is finite. For \(1\le j\le J-1\) we have \(h_{0}\le x_{j}<R\), whence
\begin{equation}\label{eq:grid-geometry}
h_{0}\le h_{j}=h(x_{j})\le x_{j},\qquad h_{j}\le h(R)=1.
\end{equation}
Moreover, \(h_{0}\le1\), since \(\varepsilon\le1\).

\emph{Step 2: error bound.} Let \(f\in F_\mu\) and \(|\eta_{j,i}|\le\delta\). By linearity, for \(t\in(x_{j},x_{j+1}]\) the approximate derivative equals \((P_{I_{j}}f)^{(r)}+N_{I_{j}}^{(r)}\), where \(N_{I_{j}}\) is the polynomial of Lemma~\ref{lem:interpolation} built from the errors \(\eta_{j,1},\ldots,\eta_{j,2\mu}\). Therefore, for \(t\in(x_{j},x_{j+1}]\cap(0,R]\), by the triangle inequality,
\begin{equation}\label{eq:cell-split}
|f^{(r)}(t)-(A_{\varepsilon}y)(t)|e^{-t/2}
\le|(f-P_{I_{j}}f)^{(r)}(t)|e^{-t/2}+|N_{I_{j}}^{(r)}(t)| .
\end{equation}
Note that in the second term on the right-hand side the factor \(e^{-t/2}\) is omitted, since \(e^{-t/2}\le1\).
The grid steps are chosen so that on each cell
\[
h_j^{\varkappa}\max\{x_j,h_j\}^{-\mu}=\varepsilon,\qquad 0\le j<J.
\]
For \(j=0\) the left-hand side equals \(h_0^d\), and for \(j\ge1\), by~\eqref{eq:grid-geometry}, it equals \(h(x_j)^{\varkappa}x_j^{-\mu}\).
By Lemma~\ref{lem:interpolation} the right-hand side of~\eqref{eq:cell-split} does not exceed \(C(\varepsilon+\delta h_j^{-r})\le C(\varepsilon+\delta h_0^{-r})\).
For \(t>R\) the algorithm returns zero, and Lemma~\ref{lem:tail} implies \(e^{-t/2}|f^{(r)}(t)|\le CR^{-\mu}=C\varepsilon\).
Thus, with a constant \(C_{1}\) depending only on \((\mu,r)\), we have
\begin{equation}\label{eq:upper-error}
\|f^{(r)}-A_{\varepsilon}y\|_{Y}\le C_{1}\bigl(\varepsilon+\delta h_{0}^{-r}\bigr)=C_{1}\bigl(\varepsilon+\delta \varepsilon^{-r/d}\bigr).
\end{equation}
The width of every cell is at least \(h_{0}\). This is what controls the contribution of the errors in all cells.

\emph{Step 3: number of observations.} Let \(\beta=d/\varkappa\in(0,1)\). Then \(\beta-1=-\mu/\varkappa\). For \(1\le j\le J-1\), by~\eqref{eq:grid-geometry}, \(x_{j+1}=x_{j}+h_{j}\le2x_{j}\), and by the mean value theorem
\begin{equation}\label{eq:increment}
x_{j+1}^\beta-x_{j}^\beta
\ge\beta x_{j+1}^{\beta-1}h(x_{j})
\ge\beta(2x_{j})^{-\mu/\varkappa}h(x_{j})
=\beta2^{-\mu/\varkappa}\varepsilon^{1/\varkappa}.
\end{equation}
Let \(J\ge3\). Summing~\eqref{eq:increment} over \(1\le j\le J-2\) and taking into account that \(x_{J-1}<R\), we obtain
\[
(J-2)\,\beta2^{-\mu/\varkappa}\varepsilon^{1/\varkappa}\le x_{J-1}^\beta-x_{1}^\beta<R^{\beta}.
\]
Including the cases \(J=1,2\), we have for all \(J\ge1\)
\[
J\le2+\frac{\varkappa}{d}2^{\mu/\varkappa}\varepsilon^{-1/\varkappa}R^{d/\varkappa}=2+\frac{\varkappa}{d}2^{\mu/\varkappa}\varepsilon^{-1/\mu},
\]
because
\[
\frac1\varkappa+\frac{d}{\mu \varkappa}=\frac{\mu+d}{\mu \varkappa}=\frac1\mu.
\]
Since \(\varepsilon^{-1/\mu}\ge1\), with the constant~\eqref{eq:Cstar} we obtain
\begin{equation}\label{eq:count}
2\mu J\le C_*\varepsilon^{-1/\mu}.
\end{equation}

\emph{Step 4: choice of the parameter.} For \(\varepsilon\le1\), the relations~\eqref{eq:E-choice} and~\eqref{eq:count} imply simultaneously
\[
2\mu J\le C_*\varepsilon^{-1/\mu}\le n,\qquad
\delta\varepsilon^{-r/d}\le\varepsilon,
\]
because \(\varepsilon\ge C_*^\mu n^{-\mu}\), \(\varepsilon\ge\delta^q\) and \(1/q=1+r/d\).
By~\eqref{eq:upper-error} the error does not exceed \(2C_1\varepsilon\).
For \(\varepsilon>1\) the error of the zero algorithm is at most the norm \(C_S\) of the operator \(S\) of Lemma~\ref{lem:boundedness}. Since \(C_*\ge1\), in both cases
\[
e(A_{n,\delta};F_\mu,\delta)\le\max\{2C_1,C_S\}\min\{1,\varepsilon\}
\le C_*^\mu\max\{2C_1,C_S\}\min\{1,n^{-\mu}+\delta^q\}.
\]
Thus the proposition is proved with the constant \(C=C_*^{\mu}\max\{2C_{1},C_{S}\}\).\hfill\(\square\)

\begin{remark}\label{rem:known-case}
In the special case \(r=0\), \(\delta=0\) the order \(n^{-\mu}\) of the upper bound of Proposition~\ref{prop:upper} for linear algorithms using exact values also follows from~\cite[Theorem~2.9(i), Corollary~2.12]{b22} and~\cite[Theorem~1.1]{b18} together with local interpolation near zero.
\end{remark}

\begin{remark}\label{rem:summation}
Following~\cite[Section~2.8.1]{b29}, we call a problem well-posed if its solution can be approximated with accuracy of order \(O(\delta)\). It follows from~\eqref{eq:upper-error} that for \(r=0\) the problem of numerical summation, that is, of recovering the function \(f\) itself from its noisy values, is well-posed in the metric of \(Y\). Indeed, for \(r=0\) the second term in~\eqref{eq:upper-error} equals \(C_{1}\delta\) and depends neither on the number of observations nor on the cell widths, and \(q=1\). Therefore, by~\eqref{eq:prop-upper}, for \(n\ge\delta^{-1/\mu}\) the error of the algorithm \(A_{n,\delta}\) does not exceed \(2C\delta\).

For comparison, according to~\cite[Remark~4.9]{b30}, the summation of Fourier--Laguerre series in the metric of \(Y\) is well-posed when the noise in the coefficients is bounded in~\(\ell_{1}\) and ill-posed when it is bounded in~\(\ell_{p}\), \(p>1\). In particular, when the error of each coefficient is at most \(\delta\) (\(p=\infty\)), the contribution of the errors to the bound for the summation method with \(N\) coefficients grows with \(N\) \cite[Lemma~2.3]{b30}, whereas in~\eqref{eq:upper-error} with \(r=0\) it does not depend on the number of values.
\end{remark}

\subsection{Where balancing takes place}

\begin{remark}\label{rem:balance}
Balancing is present in the construction, but the controlling parameter here is the width $h_{0}$ of the leftmost cell and not the number of observations.
It is $h_{0}$ that determines both the configuration of the cells and the number of interpolation nodes.
The parameters \(R\) and \(h(x)\) are related to \(h_{0}\) in such a way that the interior cells and the region \(t>R\) make the same contribution to the first term of the bound~\eqref{eq:upper-error}
as the leftmost cell:
\[
h(x_{j})^{\varkappa}x_{j}^{-\mu}=\varepsilon,\qquad R^{-\mu}=\varepsilon,\qquad \varepsilon=h_{0}^{d}.
\]
Therefore the bound~\eqref{eq:upper-error} depends on the single parameter \(h_{0}\):
\begin{equation}\label{eq:balance}
\|f^{(r)}-A_{\varepsilon}y\|_{Y}\le C_{1}\bigl(h_{0}^{d}+\delta h_{0}^{-r}\bigr).
\end{equation}
The first term on the right-hand side of (\ref{eq:balance}), the interpolation error near zero, grows with \(h_{0}\);
the second, the contribution of the errors in the input data, does not increase for \(r\ge1\) and equals \(\delta\) for \(r=0\). For \(0<\delta\le1\) they are equal when
\[
h_{0}=\delta^{1/(d+r)}=\delta^{1/(\mu-1/2)},
\]
and then both are equal to
\[
h_{0}^{d}=\delta^{d/(\mu-1/2)}=\delta^{q}.
\]
The condition \(\varepsilon\ge\delta^{q}\) in~\eqref{eq:E-choice} means exactly that
\[
h_{0}\ge\delta^{1/(\mu-1/2)},
\]
that is, the second term in~\eqref{eq:balance} does not exceed the first. The number of observations gives a second restriction from below:
by~\eqref{eq:count}, \(n\) values are sufficient for every \(\varepsilon\ge C_*^{\mu}n^{-\mu}\), that is, for \(h_{0}\ge(C_*/n)^{\mu/d}\). The quantity \(\varepsilon\) in~\eqref{eq:E-choice} is of the order of the larger of the two restrictions.
Hence for \(\varepsilon\le1\) two situations are possible.
\begin{itemize}
\item If \(\delta^{q}\ge C_*^{\mu}n^{-\mu}\) (the error in the input data dominates), then
\[
\delta^{q}\le \varepsilon\le2\delta^{q},\qquad \delta^{1/(\mu-1/2)}\le h_{0}\le2^{1/d}\delta^{1/(\mu-1/2)},
\]
and the algorithm uses only
\[
2\mu J\le C_*\varepsilon^{-1/\mu}\le C_*\delta^{-q/\mu}
\]
values; it does not need the rest of the \(n\) allowed values.
\item If \(\delta^{q}<C_*^{\mu}n^{-\mu}\), then
\[
C_*^{\mu}n^{-\mu}\le\varepsilon<2C_*^{\mu}n^{-\mu},\qquad (C_*/n)^{\mu/d}\le h_{0}<2^{1/d}(C_*/n)^{\mu/d},
\]
and the contribution of the errors in the input data does not exceed \(\varepsilon\) and is not dominant.
\end{itemize}
\end{remark}

\subsection{Information complexity}

Fix a constant \(K>0\) and for \(0<\delta\le1\) put
\begin{equation}\label{eq:nmin}
n_{\min}(\delta)=\min\bigl\{n\in\mathbb N:\ E_{n,\mu,r}(\delta)\le K\delta^{q}\bigr\}
\end{equation}
(the minimum over the empty set is taken to be \(+\infty\)). This is the smallest number of values for which, up to the constant \(K\), the order of accuracy \(\delta^{q}\), unimprovable by Theorem~\ref{thm:main}, is attained. The quantity \(E_{n,\mu,r}(\delta)\) does not increase in \(n\): an algorithm making at most \(n\) observations is also admissible among the algorithms with at most \(n+1\) observations, and the infimum over a larger set is not larger. Therefore the set in~\eqref{eq:nmin} contains, together with each of its elements, all larger integers, and the inequality
\[
E_{n,\mu,r}(\delta)\le K\delta^{q}
\]
holds if and only if \(n\ge n_{\min}(\delta)\).

\begin{corollary}\label{cor:info}
Let \(c\) be the lower constant in~\eqref{eq:main}, \(C\) the constant of Proposition~\ref{prop:upper} \textup(it serves as the upper constant in~\eqref{eq:main}\textup), and \(K\ge K_{0}:=2C\). Then for all \(0<\delta\le1\) the quantity \(n_{\min}(\delta)\) is defined,
\begin{equation}\label{eq:nmin-order}
\Bigl(\frac cK\Bigr)^{1/\mu}\delta^{-q/\mu}\le n_{\min}(\delta)\le2\delta^{-q/\mu},
\qquad
\frac q\mu=\frac{\mu-r-1/2}{\mu(\mu-1/2)},
\end{equation}
and
\begin{equation}\label{eq:nmin-accuracy}
c\,\delta^{q}\le E_{n_{\min}(\delta),\mu,r}(\delta)\le K\delta^{q}.
\end{equation}
Moreover, the algorithm \(A_{n_{\min}(\delta),\delta}\) uses at most \(n_{\min}(\delta)\) values, and
\[
e(A_{n_{\min}(\delta),\delta};F_\mu,\delta)\le C\Bigl(1+\frac Kc\Bigr)\delta^{q}.
\]
Thus, for fixed \(K\ge K_{0}\), with constants depending only on \(\mu\), \(r\) and \(K\),
the quantity \(n_{\min}(\delta)\) is of order \(\delta^{-q/\mu}\), and \(E_{n_{\min}(\delta),\mu,r}(\delta)\) is of order \(\delta^{q}\).
\end{corollary}

\noindent\textit{Proof.}
Let \(0<\delta\le1\) and \(n_{0}=\lceil\delta^{-q/\mu}\rceil\). Then \(n_{0}^{-\mu}\le\delta^{q}\), and by Proposition~\ref{prop:upper}
\[
E_{n_{0},\mu,r}(\delta)\le e(A_{n_{0},\delta};F_\mu,\delta)\le C\bigl(n_{0}^{-\mu}+\delta^{q}\bigr)\le2C\delta^{q}\le K\delta^{q}.
\]
Hence \(n_{\min}(\delta)\) is defined and, since \(\delta^{-q/\mu}\ge1\),
\[
n_{\min}(\delta)\le n_{0}<\delta^{-q/\mu}+1\le2\delta^{-q/\mu}.
\]
This gives the right-hand inequality in~\eqref{eq:nmin-order}.
Since \(n_{\min}(\delta)\ge1\) and \(\delta\le1\), the quantities \(n_{\min}(\delta)^{-\mu}\) and \(\delta^{q}\) are at most one.
Therefore the lower bound in~\eqref{eq:main} and the definition of \(n_{\min}(\delta)\) give
\begin{equation}   \label{n_min}
c\max\bigl\{n_{\min}(\delta)^{-\mu},\delta^{q}\bigr\}\le c\min\bigl\{1,n_{\min}(\delta)^{-\mu}+\delta^{q}\bigr\}\le E_{n_{\min}(\delta),\mu,r}(\delta)\le K\delta^{q}.
\end{equation}
This yields~\eqref{eq:nmin-accuracy}.
Moreover, (\ref{n_min}) implies
$c n_{\min}(\delta)^{-\mu} \le K\delta^{q}$, which
is equivalent to the left-hand inequality in~\eqref{eq:nmin-order}. Finally, by Proposition~\ref{prop:upper} the algorithm \(A_{n_{\min}(\delta),\delta}\) uses at most \(n_{\min}(\delta)\) values and
\[
e(A_{n_{\min}(\delta),\delta};F_\mu,\delta)\le C\bigl(n_{\min}(\delta)^{-\mu}+\delta^{q}\bigr)\le C\Bigl(1+\frac Kc\Bigr)\delta^{q}.
\]
The equality for \(q/\mu\) in~\eqref{eq:nmin-order} follows from \(q=d/(\mu-1/2)\) and \(d=\mu-r-1/2\).\hfill\(\square\)

\begin{remark}\label{rem:b1}
We compare the bounds obtained for \(r\ge1\) with the results of~\cite{b1}, where the data are Fourier--Laguerre coefficients. In~\cite{b1}, for \(s=2\), the error of the summation method with \(N\) coefficients whose errors are bounded in \(\ell_{p}\), \(1\le p\le\infty\), is estimated in the proof of Theorem~2.5 by the majorant
\begin{equation}  \label{major}
\lesssim N^{-(\mu-r-1/2)}+\delta N^{r+1-1/p},
\end{equation}
and the single parameter \(N\) determines both the amount of information and the regularization; the terms on the right-hand side of
(\ref{major}) are balanced for \(N\) of order \(\delta^{-1/(\mu+1/2-1/p)}\).
Here the number of values \(n\) and the noise level \(\delta\) enter the answer additively (Theorem~\ref{thm:main}). In~\cite{b1} the lower bound \(c\max\{\delta^{(\mu-r-1/2)/(\mu+1/2-1/p)},N^{-(\mu-r-1/2)}\}\) is proved for all \(N\) (Theorem~4.4), and the matching upper bound is proved for \(N\) of order \(\delta^{-1/(\mu+1/2-1/p)}\) (Theorem~4.5) and for all \(N\ge\tilde c_{0}\delta^{-1/(\mu+1/2-1/p)}\) (Corollary~4.6(ii)); for smaller \(N\) the upper bound follows from~(\ref{major}).
The way in which the amount of input information affects the error is also different:
for the summation method of~\cite{b1} the term \(\delta N^{r+1-1/p}\), caused by the errors in the input data, grows
with the number of coefficients used, whereas here the contribution of the errors does not exceed, for any \(n\), \(C\delta h_{0}^{-r}\le C\delta^{q}\) (Remark~\ref{rem:balance}).
We add that for Fourier--Laguerre coefficients the order \(\delta^{-1/(\mu+1/s-1/p)}\) of the information complexity, in which the exponent does not depend on \(r\), was obtained in~\cite[Theorem~4.8, Remark~4.9]{b1}. For function values the exponent in~\eqref{eq:nmin-order} equals \(q/\mu=(\mu-r-1/2)/(\mu(\mu-1/2))\) and depends on \(r\).
\end{remark}

\subsection{Algorithmic complexity}

We count as one operation an addition, subtraction, multiplication, division or comparison of two numbers, as well as the evaluation of a power \(x^{\gamma}\) with a fixed exponent \(\gamma\) for \(x>0\) and, if \(\gamma>0\), also for \(x=0\). Operations on integer indices (loop counters, choosing the midpoint in bisection, termination tests on an index) and access to an array element by its index are not counted. All quantities that depend only on \((\mu,r)\) and the nodes \(\xi_{i}\), including \(C_*^{\mu}\) and the coefficients of the polynomials \(\ell_{i}^{(r)}\), are computed once, before the algorithm runs. For \(\varepsilon>1\) the approximate solution is identically zero, and after \(\varepsilon\) has been computed and compared with one no further computation is needed. Therefore, from now on, \(\varepsilon\le1\).

\begin{lemma}\label{lem:cost}
There exist constants \(c_{1},c_{2},c_{3}\) depending only on \((\mu,r)\) such that for all \(n\ge1\), \(\delta\ge0\) with \(\varepsilon\le1\) the following statements~(i)--(iii) hold.
\begin{enumerate}
\item[(i)] Computing \(\varepsilon\), \(h_{0}\), \(R\), the grid \(x_{0},\ldots,x_{J}\), the number \(J\) and all nodes \(x_{j,i}\) requires at most \(c_{1}n\) operations.
\item[(ii)] From the data \(y\) the coefficients of all the polynomials
\[
B_{j}(u)=h_{j}^{-r}\sum_{i=1}^{2\mu}y_{j,i}\,\ell_{i}^{(r)}(u),\qquad 0\le j\le J-1,
\]
are computed in at most \(c_{2}n\) operations.
\item[(iii)] After that, the value \((A_{n,\delta}y)(t)\) at one point \(t>0\) is computed in at most \(\log_{2}n+c_{3}\) operations.
\end{enumerate}
\end{lemma}

\noindent\textit{Proof.}
By Step~4 of the proof of Proposition~\ref{prop:upper} the number of observations \(2\mu J\) does not exceed \(n\); in particular, \(J\le n\). Put \(m=2\mu-1-r\).

(i) Computing \(\varepsilon\), \(h_{0}\), \(R\) and \(\varepsilon^{1/\varkappa}\) and comparing \(\varepsilon\) with one require at most \(8\) operations. Each step of the grid, that is, the evaluation of \(x_{j}^{\mu/\varkappa}\), multiplication by \(\varepsilon^{1/\varkappa}\), an addition and a comparison with \(R\), requires \(4\) operations, at most \(4J\) in total. Finding the lengths \(h_{j}\) requires \(J\) subtractions, and finding the nodes \(x_{j,i}\) requires \(4\mu J\) operations. In total this is at most
\[
8+(5+4\mu)J\le c_{1}n.
\]

(ii) Let
\[
\ell_{i}^{(r)}(u)=\sum_{k=0}^{m}a_{ik}u^{k}.
\]
Then
\[
B_{j}(u)=\sum_{k=0}^{m}b_{jk}u^{k},\qquad b_{jk}=h_{j}^{-r}\sum_{i=1}^{2\mu}a_{ik}y_{j,i}.
\]
For one cell we need one operation to obtain \(h_{j}^{-r}\) and at most \(4\mu\) operations to compute each \(b_{jk}\).
In total this is at most
\[
\bigl(1+4\mu(m+1)\bigr)J\le c_{2}n
\]
operations.

(iii) For \(t>R\) (one comparison) the approximate solution is zero.
Otherwise \(x_{0}<t\le x_{J}\), and the index \(j\) with \(t\in(x_{j},x_{j+1}]\) is found by bisection in the increasing array \(x_{0}<\cdots<x_{J}\) in at most
\[
\lceil\log_{2}J\rceil\le\log_{2}n+1
\]
comparisons. By~\eqref{eq:output} we have
\[
(A_{n,\delta}y)(t)=B_{j}\Bigl(\frac{t-x_{j}}{h_{j}}\Bigr).
\]
Here the argument is computed in \(2\) operations and the value of the polynomial of degree \(m\) by Horner's scheme~\cite[\S\,4.6.4]{b23}
in \(2m\) operations. In total this is at most \(\log_{2}n+2m+4\) operations.\hfill\(\square\)

We define the algorithmic complexity of the problem following the standard model of computation of information-based complexity~\cite[Ch.~5, \S\S\,5.2--5.4]{b26}, \cite[Section~2.9]{b25}. An algorithm is written as a program. A program works with real variables, variables with values in~\(Y\), logical variables and integer indices. The constants of a program may be arbitrary real numbers and arbitrary elements of~\(Y\); they may depend on~\(\delta\), that is, precomputation is allowed~\cite[Section~2.9, NR~2.35]{b25}. The elementary operations are the operations of Lemma~\ref{lem:cost} on real numbers (addition, subtraction, multiplication, division and comparison of two numbers, evaluation of a power \(x^{\gamma}\)), as well as the addition of two elements of~\(Y\) and the multiplication of an element of~\(Y\) by a real number. Each elementary operation has unit cost. Assignment, logical operations, operations on integer indices and access to an array element by its index are free. A real number influences logical values and indices only through comparisons. An {\it observation} is an action that, given the value \(x>0\) of a real expression, returns a number \(f(x)+\eta\), \(|\eta|\le\delta\). The observation itself is not counted as an elementary operation.

For all \(f\in F_\mu\) and all admissible errors the program must perform a finite number of actions, observe only at points \(x>0\) and return an output. The output is the value, at the moment when the program terminates, of a variable with values in~\(Y\) that is designated in advance, in the text of the program, as the output variable. Choosing the next point from the values already received and stopping depending on the data are allowed, as in Section~2. By \(\operatorname{cost}(P)\) we denote the supremum (possibly \(+\infty\)) over \(f\in F_\mu\) and admissible errors of the number of elementary operations performed by the program~\(P\), and by \(e(P;F_\mu,\delta)\) the error defined as in~\eqref{eq:radius} with the output of the program in place of \(\Phi_{m}(y_{1},\ldots,y_{m})\). For \(K>0\) and \(0<\delta\le1\) put
\begin{equation}\label{eq:alg-complexity}
A_{K}(\delta)=\inf\bigl\{\operatorname{cost}(P):\ e(P;F_\mu,\delta)\le K\delta^{q}\bigr\}.
\end{equation}
This is the smallest number of elementary operations for which, with the constant~\(K\), the unimprovable order of accuracy~\(\delta^{q}\) is attained.

Note that an observation can enter the output of a program only through an operation. This is essential.
If a set of real numbers together with a fixed rule for its interpretation were regarded as an output,
then the data \(y_{j,i}\) themselves, written in the Lagrange basis of the cells, would already be the output of the algorithm
\(A_{n,\delta}\), and the number of operations would be zero (cf.~\cite[Ch.~5, Corollary~4.1]{b26}).

\begin{theorem}\label{thm:alg}
Let \(C\) be the constant of Proposition~\ref{prop:upper}, \(c_{2}\) the constant of Lemma~\ref{lem:cost}, \(K\ge K_{0}=2C\), and let \(c_{\rm I}>0\) be the constant of Lemma~\ref{lem:n-term} (it depends only on \(\mu\) and \(r\)). Then for \(0<\delta\le1\)
\begin{equation}\label{eq:alg-order}
\frac12\Bigl(\Bigl(\frac{c_{\rm I}}{K}\Bigr)^{1/\mu}\delta^{-q/\mu}-1\Bigr)
\le A_{K}(\delta)
\le(c_{2}+2)\bigl\lceil\delta^{-q/\mu}\bigr\rceil
\le2(c_{2}+2)\delta^{-q/\mu}.
\end{equation}
Consequently, for
\[
0<\delta\le\min\{1,\delta_{1}\},\qquad \delta_{1}=\Bigl(\frac{c_{\rm I}}{2^{\mu}K}\Bigr)^{1/q},
\]
with constants depending only on \(\mu\), \(r\) and \(K\),
the quantities \(A_{K}(\delta)\) and \(n_{\min}(\delta)\) are of order \(\delta^{-q/\mu}\).
The upper bound is given by a program that implements \(A_{n_{0},\delta}\) of Section~5.1 with \(n_{0}=\lceil\delta^{-q/\mu}\rceil\): it computes the coefficients of the polynomials \(B_{j}\) of Lemma~\ref{lem:cost}(ii) and returns the linear combination of fixed elements of \(Y\) with these coefficients, and for \(\varepsilon>1\) it returns the constant \(0\in Y\).
\end{theorem}

\noindent\textit{Proof.}
\emph{Upper bound.} Let \(n_{0}=\lceil\delta^{-q/\mu}\rceil\). By the proof of Corollary~\ref{cor:info} we have \(e(A_{n_{0},\delta};F_\mu,\delta)\le K\delta^{q}\). If \(\varepsilon>1\) in~\eqref{eq:E-choice}, then the output of \(A_{n_{0},\delta}\) is the constant \(0\in Y\), and no operations are needed. Let \(\varepsilon\le1\). By~\eqref{eq:output}, in the notation of Lemma~\ref{lem:cost},
\[
A_{n_{0},\delta}y=\sum_{j=0}^{J-1}\sum_{k=0}^{m}b_{jk}\,g_{jk},\qquad
g_{jk}(t)=\Bigl(\frac{t-x_{j}}{h_{j}}\Bigr)^{k}\chi_{j}(t),
\]
where \(m=2\mu-1-r\) and \(\chi_{j}\) is the indicator function of the set \((x_{j},x_{j+1}]\cap(0,R]\). The nodes, the numbers \(h_{j}^{-r}\) and the functions \(g_{jk}\in Y\) depend only on \((n_{0},\delta,\mu,r)\) and serve as constants of the program. By Lemma~\ref{lem:cost}(ii) the coefficients \(b_{jk}\) are computed in at most \(c_{2}n_{0}\) operations. The sum contains \((m+1)J\le2\mu J\le n_{0}\) terms and is computed with \((m+1)J\) multiplications and \((m+1)J-1\) additions in~\(Y\) (cf.~\cite[Ch.~5, Example~4.2]{b26}, \cite[Theorem~2.19(ii)]{b25}). Therefore \(A_{K}(\delta)\le(c_{2}+2)n_{0}<(c_{2}+2)(\delta^{-q/\mu}+1)\le2(c_{2}+2)\delta^{-q/\mu}\).

\emph{Lower bound.} Let \(P\) be a program with \(e(P;F_\mu,\delta)\le K\delta^{q}\), and let \(k\) be the number of observations used in its zero-data run, that is, in its run for \(f=0\in F_\mu\) and zero errors (an observation is said to be \emph{used} if its value is an argument of at least one operation). An operation has at most two arguments, so \(k\le2\operatorname{cost}(P)\).

Put \(n'=\max\{k,1\}\). By Lemma~\ref{lem:n-term} with \(n'\) in place of \(n\), one of the functions \(g=f_{s_{j}}\in F_\mu\) vanishes at the points of these \(k\le n'\) observations, and \(\|g^{(r)}\|_{Y}\ge c_{\rm I}n'^{-\mu}\). For the inputs \(\pm g\) with zero errors the program performs the same actions as in the zero-data run and returns the same output. Indeed, by induction on the number of actions, the arguments of all operations, including the comparisons that determine the branch, coincide in all three runs: they are constants, results of previous operations and used observations, which are equal to zero. An observation point is positive, so it is not the value of an observation of the zero-data run but a constant or the result of an operation. Hence in all three runs the branches of the program, the observation points and the set of used observations coincide; unused observations do not influence the course of the computation, because a real number influences the branch only through a comparison, and a comparison is an operation. It follows, as in the proof of Lemma~\ref{lem:zero-transcript}, that
\[
K\delta^{q}\ge e(P;F_\mu,\delta)\ge\|g^{(r)}\|_{Y}\ge c_{\rm I}n'^{-\mu},
\qquad\text{that is,}\qquad
n'\ge k_*:=\Bigl(\frac{c_{\rm I}}{K}\Bigr)^{1/\mu}\delta^{-q/\mu}.
\]
Since \(k\ge n'-1\), we have \(\operatorname{cost}(P)\ge(k_*-1)/2\), and passing to the infimum over~\(P\) gives the left-hand inequality in~\eqref{eq:alg-order}. For \(\delta\le\delta_{1}\) we have \(k_*\ge2\), so \((k_*-1)/2\ge k_*/4\); together with~\eqref{eq:nmin-order} this gives the last assertion of the theorem.\hfill\(\square\)

\section{The lower bound}

In this section we prove the lower bound in~\eqref{eq:main} for all algorithms in \(\mathcal A_{n}\). Lemma~\ref{lem:graph-norm} expresses the norm of \(W_{2}^\mu\) for smooth compactly supported functions through the Laguerre operator, and Lemma~\ref{lem:zero-transcript} reduces adaptive algorithms to the points that the algorithm chooses for zero data. Then the limitation \(n^{-\mu}\) is obtained in Section~6.1 and the limitation \(\delta^{q}\) in Section~6.2.

We introduce the Laguerre operator (see~\cite[(5.1.3)]{b16} with \(\alpha=0\))
\[
\mathcal L=-tD^{2}+(t-1)D=-e^{t}D(te^{-t}D),\qquad \mathcal LL_{k}=kL_{k},\qquad k\in \mathbb{N}_0,
\]
where the last equality is the Laguerre differential equation.
By \(C^\infty[0,\infty)\) we denote the set of functions infinitely differentiable on \([0,\infty)\) (at the point \(0\), from the right). The support \(\operatorname{supp}g\) of a function \(g\) is the closure of the set of points where \(g\ne0\).

\begin{lemma}\label{lem:graph-norm}
If \(g\in C^\infty[0,\infty)\) has compact support, then
\begin{equation}\label{eq:graph-norm}
\|g\|_{W_{2}^\mu}^{2}=|\langle g,1\rangle|^{2}+
\|\mathcal L^\mu g\|_{L_{2}(e^{-t}dt)}^{2}.
\end{equation}
\end{lemma}

\noindent\textit{Proof.}
Let \(u\in C^\infty[0,\infty)\) have compact support, and let \(v\) be a polynomial.
From \(\mathcal Lu=-e^t(te^{-t}u')'\), integrating by parts twice, we obtain
\[
\langle\mathcal Lu,v\rangle=\int_0^\infty te^{-t}u'(t)v'(t)\,dt=\langle u,\mathcal Lv\rangle.
\]
Both boundary terms vanish, at \(t=0\) because of the factor \(t\) and at infinity because \(u\) has compact support.
Each \(\mathcal L^{j}g\) is smooth and vanishes outside the support of \(g\). Therefore, moving \(\mathcal L\) onto \(L_k\) successively \(\mu\) times and using \(\mathcal LL_k=kL_k\), we obtain
\[
\langle\mathcal L^\mu g,L_{k}\rangle=k^\mu\langle g,L_{k}\rangle,\qquad k\ge0.
\]
The function \(\mathcal L^\mu g\) is bounded and compactly supported, so it belongs to \(L_{2}(e^{-t}dt)\). Its Fourier--Laguerre coefficients equal \(k^\mu c_{k}\), where \(c_{k}=\langle g,L_{k}\rangle\), and for \(k=0\) the coefficient is zero. By Parseval's identity,
\[
\|\mathcal L^\mu g\|_{L_{2}(e^{-t}dt)}^{2}=\sum_{k\ge1}k^{2\mu}|c_{k}|^{2}.
\]
Since \(L_{0}(t)\equiv 1\) and \(\underline{0}=1\), we have \(\|g\|_{W_{2}^\mu}^{2}=|c_{0}|^{2}+\sum_{k\ge1}k^{2\mu}|c_{k}|^{2}\), which coincides with~\eqref{eq:graph-norm}.\hfill\(\square\)

The technique in which an algorithm is considered on zero data and the error is estimated on a pair \(\pm g\) was applied for exact data by N.~S.~Bakhvalov: to integration in~\cite[\S\,8, Theorem~15]{b45} and to the approximation of linear operators in~\cite[Theorem~2]{b34}. An admissible error that turns the data into zero was used by A.~G.~Marchuk and K.~Yu.~Osipenko~\cite[Theorem~1]{b3}. Adaptive choice, a stopping rule and data errors are considered together in~\cite[Theorem~2.15, Corollary~2.6]{b25}; see also~\cite[Theorem~1]{b19}. Below we give a direct proof for our model.

\begin{lemma}\label{lem:zero-transcript}
Let \(A\in\mathcal A_{n}\). Denote by
\[
x_{1}^{0}=x_{1},\qquad x_{i}^{0}=\psi_{i}(0,\ldots,0),\quad i\ge2,
\]
the points that the algorithm \(A\) chooses when all the values received are zero, and by \(m\) the number of observations after which the algorithm stops for zero data: \(m\) is the smallest \(i<n\) with \(\tau_{i}(0,\ldots,0)=1\), and if there is no such \(i\), then \(m=n\). If \(g\in F_\mu\) and \(|g(x_{i}^{0})|\le\delta\) for \(i=1,\ldots,m\), then
\[
e(A;F_\mu,\delta)\ge\|g^{(r)}\|_{Y}.
\]
\end{lemma}

\noindent\textit{Proof.}
For the input \(g\) put \(\eta_{i}=-g(x_{i}^{0})\), and for the input \(-g\) put \(\eta_{i}=g(x_{i}^{0})\), \(i\le m\), with \(\eta_{i}=0\) for \(i>m\). By assumption \(|\eta_{i}|\le\delta\). By induction on \(i\) we obtain: if \(y_{1}=\cdots=y_{i-1}=0\), then \(x_{i}=x_{i}^{0}\) and \(y_{i}=\pm g(x_{i}^{0})\mp g(x_{i}^{0})=0\). Hence for both inputs all observations are zero, the algorithm stops after the \(m\)th observation and returns the same output \(z_{0}=\Phi_{m}(0,\ldots,0)\). Since \(\pm g\in F_\mu\),
\[
2\|g^{(r)}\|_{Y}\le\|g^{(r)}-z_{0}\|_{Y}+\|-g^{(r)}-z_{0}\|_{Y}\le2e(A;F_\mu,\delta).
\]
Here \(z_{0}\in Y\) is this common output of the algorithm for the inputs \(g\) and \(-g\). The first inequality is the triangle inequality for \(2g^{(r)}=(g^{(r)}-z_{0})-(-g^{(r)}-z_{0})\). The terms in the middle are the errors of the algorithm \(A\) on the inputs \(g\) and \(-g\) for the chosen admissible data errors, so each of them does not exceed \(e(A;F_\mu,\delta)\).
\hfill\(\square\)

\noindent\textit{Proof of Theorem~\ref{thm:main}.} The upper bound in~\eqref{eq:main} was proved in Proposition~\ref{prop:upper}. The lower bound is composed of two limitations, which are obtained in Sections~6.1 and~6.2. The proof is completed at the end of Section~6.2.

\subsection{Limitation due to the number of points}

Choose an infinitely differentiable function \(\phi\) with compact support in \((0,1)\) (\(\phi\in C_{c}^\infty(0,1)\)) such that \(\phi^{(r)}(u_*)\ne0\) at some point \(u_*\in(0,1)\), and for \(x\ge1\), with a constant \(c_*>0\) chosen below, put
\begin{equation}   \label{f_x}
f_{x}(t)=c_*e^{x/2}x^{-\mu}\phi(t-x).
\end{equation}
The function \(f_{x}\) is infinitely differentiable on \([0,\infty)\) and vanishes outside \([x,x+1]\), so Lemma~\ref{lem:graph-norm} applies to it. We estimate the two terms in~\eqref{eq:graph-norm}.

Put \(u=t-x\). Then \(\mathcal L=x\mathcal A+\mathcal B\), where \(\mathcal A=-D_{u}^{2}+D_{u}\) and \(\mathcal B=-uD_{u}^{2}+(u-1)D_{u}\) are operators in \(u\) that do not depend on \(x\). Expanding \((x\mathcal A+\mathcal B)^\mu\), we obtain
\[
\mathcal L^\mu f_{x}(x+u)=c_*e^{x/2}x^{-\mu}\sum_{k=0}^{\mu}x^{k}(\mathcal P_{k}\phi)(u),
\]
where \(\mathcal P_{k}\) is the sum of all products of \(k\) operators \(\mathcal A\) and \(\mu-k\) operators \(\mathcal B\) taken in any order. The functions \(\mathcal P_{k}\phi\) are bounded and vanish outside \((0,1)\), and for \(x\ge1\) we have \(x^{k-\mu}\le1\). Therefore \(\mathcal L^\mu f_{x}\) vanishes outside \([x,x+1]\),
\[
|\mathcal L^\mu f_{x}(t)|\le C_{\mathcal L}c_*e^{x/2},\qquad C_{\mathcal L}=\sum_{k=0}^{\mu}\|\mathcal P_{k}\phi\|_\infty,
\]
and
\[
\|\mathcal L^\mu f_{x}\|_{L_{2}(e^{-t}dt)}^{2}=\int_{x}^{x+1}|\mathcal L^\mu f_{x}(t)|^{2}e^{-t}\,dt\le C_{\mathcal L}^{2}c_*^{2}e^{x}\int_{x}^{\infty}e^{-t}\,dt=C_{\mathcal L}^{2}c_*^{2}.
\]
Further, \(|\phi(t-x)|\le\|\phi\|_\infty\), so
\[
|\langle f_{x},1\rangle|\le c_*e^{x/2}x^{-\mu}\|\phi\|_\infty\int_{x}^{x+1}e^{-t}\,dt\le c_*\|\phi\|_\infty e^{-x/2}.
\]
Put \(c_*=(\|\phi\|_\infty^{2}+C_{\mathcal L}^{2})^{-1/2}\), where the constants \(C_{\mathcal L}\) and \(c_*\) depend only on \(\mu\) and \(\phi\).

By~\eqref{eq:graph-norm} we have \(\|f_{x}\|_{W_{2}^\mu}^{2}\le c_*^{2}\bigl(\|\phi\|_\infty^{2}+C_{\mathcal L}^{2}\bigr)=1\), that is, all \(f_{x}\), \(x\ge1\), belong to \(F_\mu\). Finally, \(f_{x}^{(r)}(t)=c_*e^{x/2}x^{-\mu}\phi^{(r)}(t-x)\). This function is continuous, so its norm in \(Y\) is at least its value multiplied by the weight at the point \(t=x+u_*\):
\begin{equation}\label{eq:fx-lower}
\|f_{x}^{(r)}\|_{Y}\ge c_*e^{x/2}x^{-\mu}|\phi^{(r)}(u_*)|e^{-(x+u_*)/2}=c_*|\phi^{(r)}(u_*)|e^{-u_*/2}x^{-\mu}.
\end{equation}

Deriving a lower bound from \(n+1\) functions with disjoint supports is a well-known technique: in~\cite[Proposition~1.3.5(a)]{b47} it is stated for the approximation of the function itself, including approximation by adaptive methods. Here, for the class \(F_\mu\), the position of the intervals and the factor \(e^{x/2}x^{-\mu}\) are chosen, and the norm of the derivative is estimated.

\begin{lemma}\label{lem:n-term}
Let \(n\ge1\), \(s_{j}=n+1+2j\), \(0\le j\le n\), and let \(t_{1},\ldots,t_{m}\), \(0\le m\le n\), be arbitrary points of the half-line \((0,\infty)\). Then at least one of the \(n+1\) functions \(f_{s_{j}}\) vanishes at all the points \(t_{1},\ldots,t_{m}\), and for this function
\[
\|f_{s_{j}}^{(r)}\|_{Y}\ge c_{\rm I}n^{-\mu},\qquad c_{\rm I}=4^{-\mu}e^{-1/2}c_*|\phi^{(r)}(u_*)|.
\]
\end{lemma}

\noindent\textit{Proof.}
The supports of the functions \(f_{s_{j}}\) lie in the intervals \([s_{j},s_{j}+1]\), and adjacent intervals are separated by gaps of length \(1\), so the intervals are disjoint. Each of the \(m\le n\) points \(t_{l}\) lies in at most one of the \(n+1\) intervals. Hence at least one interval \([s_{j},s_{j}+1]\) contains none of these points, and the corresponding function \(f_{s_{j}}\) vanishes at all the points \(t_{l}\). Since \(s_{j}\le3n+1\le4n\) and \(u_*<1\), by~\eqref{eq:fx-lower}
\[
\|f_{s_{j}}^{(r)}\|_{Y}\ge c_*|\phi^{(r)}(u_*)|e^{-1/2}s_{j}^{-\mu}\ge c_*|\phi^{(r)}(u_*)|e^{-1/2}4^{-\mu}n^{-\mu}.\qquad\square
\]

Let \(A\in\mathcal A_{n}\), \(\delta\ge0\), and let \(x_{1}^{0},\ldots,x_{m}^{0}\), \(m\le n\), be the points of Lemma~\ref{lem:zero-transcript}. By Lemma~\ref{lem:n-term} one of the functions \(g=f_{s_{j}}\in F_\mu\) vanishes at all these points, so the condition \(|g(x_{i}^{0})|\le\delta\) of Lemma~\ref{lem:zero-transcript} is satisfied for every \(\delta\ge0\). Combining Lemmas~\ref{lem:zero-transcript} and~\ref{lem:n-term}, we obtain \(e(A;F_\mu,\delta)\ge\|g^{(r)}\|_{Y}\ge c_{\rm I}n^{-\mu}\); the right-hand side does not depend on \(A\). Passing to the infimum over \(A\in\mathcal A_{n}\), we get
\begin{equation}\label{eq:exact-lower}
E_{n,\mu,r}(\delta)\ge c_{\rm I}n^{-\mu},\qquad n\ge1,\quad\delta\ge0.
\end{equation}

\subsection{Limitation due to the data error}

Take the function \(\phi\) and the point \(u_*\) of Section~6.1, extending \(\phi\) by zero to \([0,\infty)\), and put \(M_\phi=\|\phi\|_\infty>0\). The support of \(\phi\) is a compact set inside \((0,1)\), that is, \(\phi=0\) near the points \(0\) and \(1\), so the extended function is infinitely differentiable on \([0,\infty)\).
Let \(g(t)=a\phi(t/h)\), \(a>0\), \(0<h\le1\). Then the function \(g\) also belongs to \(C^\infty[0,\infty)\) and vanishes for \(t\ge h\), so for \(g\) Lemma~\ref{lem:graph-norm} is applicable. In the variable \(u=t/h\) we have \(D=h^{-1}D_{u}\) and \(\mathcal L=h^{-1}\mathcal L_{0}+\mathcal L_{1}\), where the operators \(\mathcal L_{0}=-uD_{u}^{2}-D_{u}\) and \(\mathcal L_{1}=uD_{u}\) do not depend on \(h\). As in Section~6.1,
\[
\mathcal L^\mu g(hu)=a\sum_{k=0}^{\mu}h^{-k}(\mathcal Q_{k}\phi)(u),
\]
where \(\mathcal Q_k\) is the sum of all ordered products of length \(\mu\) with \(k\) occurrences of \(\mathcal L_0\) and \(\mu-k\) occurrences of \(\mathcal L_1\). Since \(h^{-k}\le h^{-\mu}\),
\[
|\mathcal L^\mu g(hu)|\le ah^{-\mu}\sum_{k=0}^{\mu}\|\mathcal Q_{k}\phi\|_\infty\lesssim ah^{-\mu}.
\]
Since \(\mathcal L^\mu g=0\) for \(t\ge h\) and \(e^{-t}\le1\), we have
\[
\|\mathcal L^\mu g\|_{L_{2}(e^{-t}dt)}^{2}=\int_{0}^{h}|\mathcal L^\mu g(t)|^{2}e^{-t}\,dt\lesssim a^{2}h^{1-2\mu},
\qquad
|\langle g,1\rangle|\le\int_{0}^{h}a|\phi(t/h)|\,dt\le M_\phi ah.
\]
Because \(h\le1\) and \(1>1/2-\mu\), we have \(ah\le ah^{1/2-\mu}\), and by~\eqref{eq:graph-norm}
\begin{equation*}
\|g\|_{W_{2}^\mu}\le C_{\phi}ah^{1/2-\mu},
\end{equation*}
where the constant \(C_{\phi}\) depends only on \(\mu\) and \(\phi\).
Fix \(\theta\ge1\) such that \(\theta^{\mu-1/2}\ge C_\phi\). For any \(\delta>0\) put
\[
\delta_0=M_\phi\theta^{-(\mu-1/2)},\qquad \delta'=\min\{\delta,\delta_0\},\qquad
a=\delta'/M_\phi,\qquad h=\theta a^{1/(\mu-1/2)}.
\]
Then \(0<h\le1\), with \(h=1\) for \(\delta\ge\delta_0\). We have \(\|g\|_\infty=\delta'\le\delta\) and
\[
\|g\|_{W_{2}^\mu}\le C_{\phi}a\bigl(\theta a^{1/(\mu-1/2)}\bigr)^{1/2-\mu}=C_{\phi}\theta^{-(\mu-1/2)}\le1,
\]
that is, \(g\in F_\mu\). At the point \(hu_*\in(0,1)\) we have \(g^{(r)}(hu_*)=ah^{-r}\phi^{(r)}(u_*)\) and \(e^{-hu_*/2}\ge e^{-1/2}\). Since
\[
ah^{-r}=\theta^{-r}a^{1-r/(\mu-1/2)}=\theta^{-r}a^{q}=\theta^{-r}M_\phi^{-q}(\delta')^q,
\]
where we have used \(1-r/(\mu-1/2)=d/(\mu-1/2)=q\), we obtain
\[
\|g^{(r)}\|_{Y}\ge|g^{(r)}(hu_*)|e^{-hu_*/2}\ge e^{-1/2}|\phi^{(r)}(u_*)|\theta^{-r}M_\phi^{-q}(\delta')^q.
\]
The first inequality holds because the function \(g^{(r)}\) is continuous.

For the inputs \(\pm g\), errors of magnitude at most \(\delta'\) make it possible to obtain zero observations at all observation points. Therefore Lemma~\ref{lem:zero-transcript} gives \(E_{n,\mu,r}(\delta)\gtrsim(\delta')^q\) for every \(n\). Together with~\eqref{eq:exact-lower} we obtain
\[
E_{n,\mu,r}(\delta)
\gtrsim\max\{n^{-\mu},\min\{\delta,\delta_{0}\}^{q}\},\qquad\delta>0.
\]
Since \(\min\{\delta,\delta_0\}^q\ge\min\{1,\delta_0^q\}\min\{1,\delta^q\}\) and the maximum of two numbers is at least half their sum, we have
\[
E_{n,\mu,r}(\delta)\gtrsim\min\{1,n^{-\mu}+\delta^{q}\},
\]
because \(\delta_{0}\) depends only on \(\mu\), \(r\) and the chosen \(\phi\), \(\theta\).
For \(\delta=0\) the bound~\eqref{eq:exact-lower} is sufficient, since \(n^{-\mu}\ge\min\{1,n^{-\mu}\}\).
Together with the upper bound this proves Theorem~\ref{thm:main}.\hfill\(\square\)

\section{Numerical experiments}\label{sec:numerics}

In this section the algorithm \(A_{n,\delta}\) is tested numerically: the observed exponent of decay of the error in \(\delta\), for data errors that are worst for the algorithm, is compared with the exponent \(q\) of Theorem~\ref{thm:main}, and for quantization and for exact data we describe how the error behaves on the function of the example.

The algorithm \(A_{n,\delta}\) is implemented exactly as in Section~5.1: from the known values \(n\), \(\delta\), \(\mu\), \(r\) we compute the parameters~\eqref{param} and \(C_*\) from~\eqref{eq:Cstar}, the quantity \(\varepsilon\) from~\eqref{eq:E-choice}, then \(h_{0}\), \(R\), \(h(x)\); after that the grid \(x_{j}\) and the nodes \(x_{j,i}\) are chosen, and then the approximate derivative~\eqref{eq:output}, equal to zero for \(t>R\), is constructed. The reference nodes \(\xi_{i}\) of Section~4 are the zeros of the Chebyshev polynomial~\eqref{eq:cheb-nodes}.
For them \(\Lambda_{0},\Lambda_{1}\) equal \(6.56\), \(116\) for \(\mu=3\) and \(8.57\), \(252\) for \(\mu=4\).
The error \(\|f^{(r)}-A_{n,\delta}y\|_{Y}\) is computed as the maximum of \(e^{-t/2}|f^{(r)}(t)-(A_{n,\delta}y)(t)|\) over a grid of \(65\) points on each cell and \(4001\) points on \([R,R+120]\).
If the error \(e\) behaves like \(C\delta^{\nu}\), then the points \((\log\delta,\log e)\) lie on a straight line with slope \(\nu\). The slope of the line fitted to these points by least squares is called the \emph{slope} below. It is the observed exponent, and it is compared with the exponent \(q\) of Theorem~\ref{thm:main}.
The Python code for the experiment and its figures was written and revised with the help of Claude Opus 5.5 and Claude Opus 5.6 (Anthropic).

We consider three kinds of data errors: \emph{zero} errors, \(\eta_{j,i}=0\); \emph{quantization}, when \(y_{j,i}\) is the value rounded to the nearest multiple of the step \(2\delta\), so that \(|\eta_{j,i}|\le\delta\); and \emph{worst-case data errors} (worst for the algorithm), \(\eta_{j,i}=\pm\delta\operatorname{sign}\ell_{i}^{(r)}(\bar u)\) in all cells, where \(\bar u\in[0,1]\) is a maximum point of the function \(\sum_{i}|\ell_{i}^{(r)}(u)|\) and the larger of the results for the two signs is taken. For such errors the contribution \(N_{I_{0}}^{(r)}\) of the leftmost cell in~\eqref{eq:interpolation-noise} equals
\[
\delta h_{0}^{-r}\max_{u\in[0,1]}\sum_{i=1}^{2\mu}|\ell_{i}^{(r)}(u)|,
\]
that is, the second term in~\eqref{eq:upper-error} is attained up to a constant.

We consider the problem of recovering an impulse response from a measured step response. \\
\emph{Setting.} The stable linear plant of order twelve from~\cite[Example~3, formula~(54)]{b28} with transfer function
\begin{equation}   \label{G_p}
G(p)=\frac{(15p+1)^{2}(4p+1)(2p+1)}{(20p+1)^{3}(10p+1)^{3}(5p+1)^{3}(0.5p+1)^{3}}
\end{equation}
receives a unit step input at time \(\tau=0\). The output \(\zeta(\tau)\) is the {\it step response} of the plant, and \(\zeta'(\tau)\) is its {\it impulse response (weighting function)}. Both are determined by the function \(G\) through the Laplace transform:
\begin{equation}\label{eq:laplace}
\int_{0}^\infty e^{-p\tau}\zeta'(\tau)\,d\tau=G(p),\qquad
\int_{0}^\infty e^{-p\tau}\zeta(\tau)\,d\tau=\frac{G(p)}{p},\qquad \operatorname{Re}p>0,
\end{equation}
with \(\zeta(0)=0\). The output is measured at chosen times and rounded to the nearest multiple of \(2^{-b}\); the quantization error does not exceed half a step. In the example the measurements are simulated: the values of the step response at the nodes are computed from the function~(\ref{G_p}) by means of~\eqref{eq:laplace} and then rounded. This setting is considered in~\cite[p.~150, (1)]{b28}: the measured step response is the sum of the true one and a bounded disturbance, and differentiation amplifies the disturbances; in~\cite[Example~3]{b28} the disturbance is random, whereas here it is the quantization error.

\emph{Mapping to the class \(F_\mu\).} The model of the plant in~\cite{b28} is built from the Laguerre functions~\cite[p.~150, (3)]{b28}, equal to \(\sqrt{2a}\,e^{-a\tau}L_{i-1}(2a\tau)\), \(i\ge1\), and for this plant the parameter there is taken to be \(a=0.05\)~\cite[p.~158]{b28} (in~\cite{b28} it is denoted by \(p\)). In the dimensionless time \(t=2a\tau=0.1\,\tau\) (the parameter \(a\) has the dimension inverse to that of the time \(\tau\), so \(t\) is dimensionless) these functions equal \(\sqrt{0.1}\,e^{-t/2}L_{i-1}(t)\), that is, up to a factor they coincide with the functions \(e^{-t/2}L_{k}(t)\) corresponding to the weight \(e^{-t}\). We therefore take \(t=0.1\,\tau\) and \(\vartheta(t)=\zeta(10t)\). The substitution \(\tau=10t\) in the second equality of~\eqref{eq:laplace} gives, for \(\operatorname{Re}p>0\),
\begin{equation}\label{eq:laplace-theta}
\int_{0}^\infty e^{-pt}\vartheta(t)\,dt=\frac{G(p/10)}{p},\qquad
G(p/10)=\frac{(1.5p+1)^{2}(0.4p+1)(0.2p+1)}{(2p+1)^{3}(p+1)^{3}(0.5p+1)^{3}(0.05p+1)^{3}}.
\end{equation}
The function \(G(p/10)\) has poles of order three at \(-1/2\), \(-1\), \(-2\), \(-20\) and relative degree \(8\) (the relative degree is the difference between the degrees of the denominator and the numerator, here \(12-4=8\)), so \(\vartheta(t)=t^{8}/28+O(t^{9})\) as \(t\to0\). Since \(\sum_{k\ge0}L_{k}(t)z^{k}=(1-z)^{-1}\exp(-tz/(1-z))\) (the generating function of the Laguerre polynomials, \cite[(5.1.9)]{b16} with \(\alpha=0\)), the generating function of the Fourier--Laguerre coefficients of \(\vartheta\) equals \((1-z)^{-1}\int_{0}^\infty e^{-t/(1-z)}\vartheta(t)\,dt\). This is the left-hand side of~\eqref{eq:laplace-theta} at \(p=1/(1-z)\) multiplied by \(p\), and therefore
\[
\sum_{k\ge0}c_{k}z^{k}=G\Bigl(\frac{1}{10(1-z)}\Bigr)=\frac{(1-z)^{8}(2.5-z)^{2}(1.4-z)(1.2-z)}{(3-z)^{3}(2-z)^{3}(1.5-z)^{3}(1.05-z)^{3}},\qquad|z|<1.05.
\]
The series converges in the disk \(|z|<1.05\): the pole of the right-hand side closest to zero is the point \(z=1.05\).
Hence \(c_{k}=O(k^{2}\,1.05^{-k})\) (the contribution of the pole \(-20\) decays most slowly), and \(\vartheta\in W_{2}^\mu\) for all \(\mu\). The coefficients \(c_{k}\) were computed by division of power series with \(60\) significant digits; in the sum \(\sum_{k}\underline{k}^{\,2\mu}c_{k}^{2}\) the terms with \(k<934\) were kept, and the relative contribution of the remaining terms to the norm is less than \(10^{-14}\) for \(\mu=3,4\). Numerically,
\[
\|\vartheta\|_{W_{2}^{3}}=1.0127,\qquad\|\vartheta\|_{W_{2}^{4}}=8.4945.
\]
The function \(f=\vartheta/\|\vartheta\|_{W_{2}^\mu}\) belongs to \(F_\mu\) (this is a choice of the unit in which the output is measured), and in these units the quantization error is bounded by
\[
\delta=\frac{2^{-b-1}}{\|\vartheta\|_{W_{2}^\mu}}.
\]
The observations \(y_{j,i}=f(x_{j,i})+\eta_{j,i}\) are exactly the data of the model of Section~2, and \(f'\) is the impulse response in the same units.

\emph{Results.} Table~\ref{tab:num-step} shows the errors for quantization with step \(2^{-b}\), \(b=16\), \(20\), \(24\). The number \(n\) is chosen by the rule
\[
n=\bigl\lceil C_*\delta^{-q/\mu}\bigr\rceil,
\]
for which the terms in~\eqref{eq:E-choice} are balanced: \(\delta^{q}\le\varepsilon\le2\delta^{q}\). This value agrees in order of magnitude with~\eqref{eq:nmin-order}, and the constant \(C_*\) is needed by the algorithm: for \(n=\lceil\delta^{-q/\mu}\rceil\) we would have \(\varepsilon\approx(C_*^{\mu}+1)\,\delta^{q}>1\) for all \(b\le24\) and \(r=1\), and the algorithm would return zero (in Corollary~\ref{cor:info} this is accounted for by the large constant \(K\)). For \(n\ge2\lceil C_*\delta^{-q/\mu}\rceil\) the quantity \(\varepsilon\) does not exceed \((1+2^{-\mu})\delta^{q}\), and a further increase of \(n\) reduces \(\varepsilon\) and the bound~\eqref{eq:upper-error} by a factor of at most \(1+2^{-\mu}\), since \(\varepsilon\ge\delta^{q}\) for every \(n\); the observed error does not decrease in order of magnitude either, and for \(r=1\) and worst-case data errors it even grows slightly, because \(h_{0}\) decreases. For \(n\) from the table the algorithm uses only \(2\mu J\) values (the last column of the table). The slopes are computed over \(b=16,18,\ldots,24\). For comparison we give the norm \(\|f^{(r)}\|_{Y}\); in all entries of the table the error of the algorithm is smaller than this norm by a factor of at least \(7\).

\begin{table}[htbp]
\caption{Example: the error \(\|f^{(r)}-A_{n,\delta}y\|_{Y}\) for quantization with step \(2^{-b}\), \(n=\lceil C_*\delta^{-q/\mu}\rceil\); slopes in \(\log\delta\) for quantization (quant.) and for worst-case data errors (worst); \(n\) and the number of values used are given for \(b=24\)}\label{tab:num-step}
\small\setlength{\tabcolsep}{3pt}
\begin{center}
\begin{tabular}{|c|c|c|c|c|c|c|c|c|c|}
\hline
\(\mu\) & \(r\) & \(\|f^{(r)}\|_{Y}\) & \(b=16\) & \(b=20\) & \(b=24\) & quant. & worst & \(q\) & \(n\) (used)\\
\hline
3 & 0 & \(2.43\cdot10^{-2}\) & \(7.30\cdot10^{-6}\) & \(4.59\cdot10^{-7}\) & \(3.82\cdot10^{-8}\) & 0.94 & 1.00 & 1 & 10127 (3408)\\
3 & 1 & \(1.75\cdot10^{-2}\) & \(1.33\cdot10^{-3}\) & \(1.12\cdot10^{-4}\) & \(1.82\cdot10^{-5}\) & 0.77 & 0.60 & 0.6 & 1302 (468)\\
4 & 0 & \(2.89\cdot10^{-3}\) & \(8.86\cdot10^{-7}\) & \(5.87\cdot10^{-8}\) & \(4.37\cdot10^{-9}\) & 0.95 & 1.00 & 1 & 5303 (1888)\\
4 & 1 & \(2.09\cdot10^{-3}\) & \(2.68\cdot10^{-4}\) & \(4.22\cdot10^{-5}\) & \(3.57\cdot10^{-6}\) & 0.76 & 0.71 & 0.714 & 1549 (576)\\
\hline
\end{tabular}
\end{center}
\end{table}

\begin{figure}[htbp]
\begin{center}
\includegraphics[width=0.8\textwidth]{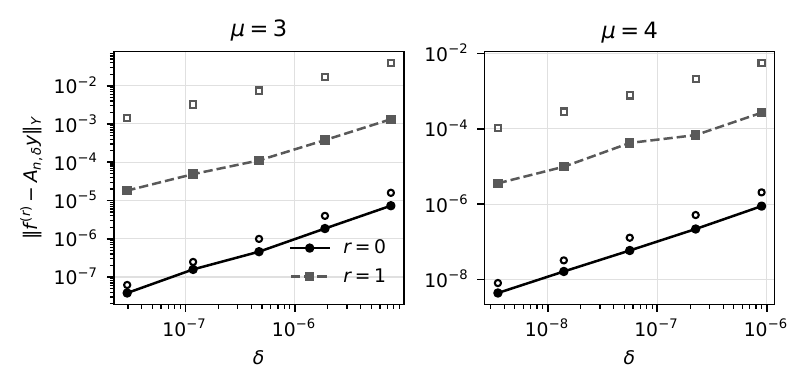}
\end{center}
\caption{Example: the error in \(Y\) as a function of \(\delta\) for quantization (lines with markers) and for worst-case data errors (open markers).}\label{fig:num-step-delta}
\end{figure}

For worst-case data errors the slope agrees with \(q\) to two digits in all four cases (Fig.~\ref{fig:num-step-delta}). The largest error for them is attained in the leftmost cell \([0,h_{0}]\), with \(h_{0}\) of order \(\delta^{1/(\mu-1/2)}\) (recall that \(h(h_{0})=h_{0}\)), as in~\eqref{eq:upper-error}.
For \(r=1\) quantization is far from the worst case: the error is \(18\)--\(77\) times smaller than for worst-case data errors; for \(r=0\) it is about half the error for worst-case data errors.

\begin{figure}[htbp]
\begin{center}
\includegraphics[width=0.75\textwidth]{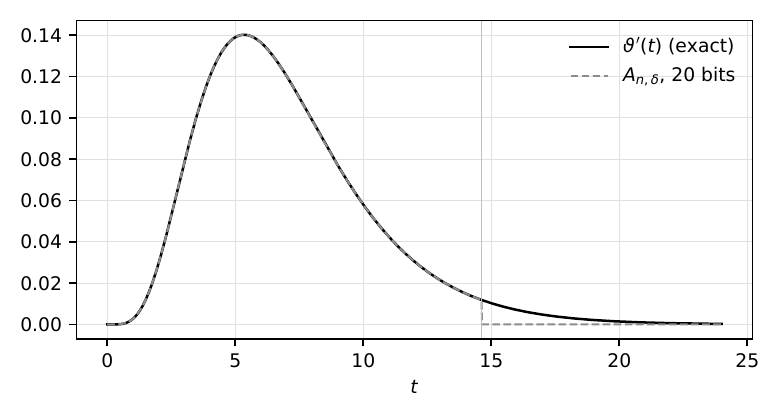}
\end{center}
\caption{Example: the impulse response \(\vartheta'\) (solid line) and its recovery \(\|\vartheta\|_{W_{2}^{3}}A_{n,\delta}y\) from values of the step response quantized with step \(2^{-20}\) (dashed line), \(\mu=3\), \(r=1\), time \(t=0.1\,\tau\); the vertical line marks the point \(R\).}\label{fig:num-impulse}
\end{figure}

Fig.~\ref{fig:num-impulse} shows the exact and the recovered impulse responses for \(\mu=3\), \(r=1\), \(b=20\) (\(n=748\), \(270\) values used, \(R=14.6\)). On \([0,R]\) the largest absolute error equals \(1.4\cdot10^{-4}\) and is attained at \(t=0.429\), whereas \(\max \vartheta'=0.140\) (at \(t=5.34\)); to the right of \(R\) the output is zero, and the error there equals \(\vartheta'(t)\le \vartheta'(R)=1.2\cdot10^{-2}\).

\begin{figure}[htbp]
\begin{center}
\includegraphics[width=0.8\textwidth]{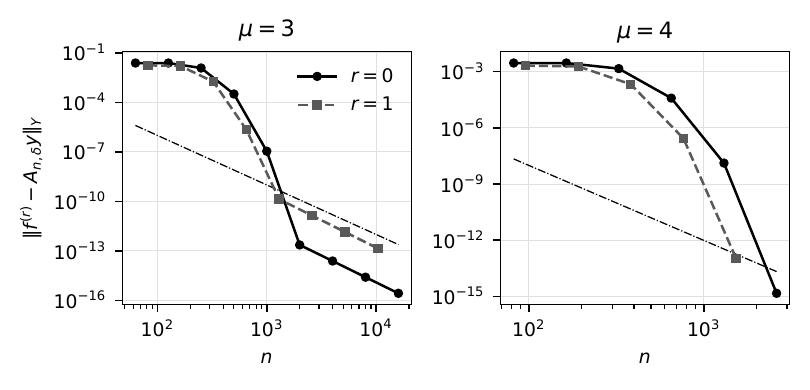}
\end{center}
\caption{Example: the error in \(Y\) for exact data as a function of \(n\); the dash-dotted line is \(n^{-\mu}\).}\label{fig:num-step-n}
\end{figure}

For exact data (\(\delta=0\)) and \(R\approx2,4,8,16\) the error in all four cases is determined by the region \(t>R\), where zero is taken as the approximate solution, that is, it equals \(\sup_{t>R}e^{-t/2}|f^{(r)}(t)|\) (Fig.~\ref{fig:num-step-n}; here \(R=n/C_*\)). As long as \(R\) is smaller than the point \(t_*\) at which the function \(e^{-t/2}|f^{(r)}(t)|\) attains its maximum (\(t_*\approx4.8\) for \(r=0\) and \(t_*\approx3.3\) for \(r=1\)), the error equals \(\|f^{(r)}\|_{Y}\), as for the zero algorithm; for \(R>t_*\) it decays exponentially in \(R\), that is, faster than any power of \(n\).

\section{Recovery from values of linear functionals}\label{lin:sec}

We show that the order in Theorem~\ref{thm:main} is preserved if, instead of function values, the values of linear functionals bounded by the uniform norm are observed with the same error \(\delta\).

\subsection{Setting and result}

As in Section~2, the values of a function \(f\in W_{2}^\mu\) are the values of its representative continuous on \((0,\infty)\) (Lemma~\ref{lem:regularity}). Put
\[
\|f\|_\infty=\sup_{t>0}|f(t)|\in[0,\infty].
\]
Denote by \(\mathcal M\) the set of linear functionals \(\lambda:W_{2}^\mu\to\mathbb R\) that are defined and finite on the whole of \(W_{2}^\mu\) and satisfy
\[
|\lambda(f)|\le\|f\|_\infty\qquad\text{whenever}\quad \|f\|_\infty<\infty.
\]
Continuity in the norm of \(W_{2}^\mu\) is not required. The functionals \(f\mapsto f(x)\), \(x>0\), belong to \(\mathcal M\): they are linear because the continuous representative is unique. The Fourier--Laguerre coefficients \(f\mapsto c_{k}=\langle f,L_{k}\rangle\) also belong to \(\mathcal M\), since by the Cauchy--Schwarz inequality
\[
\int_{0}^\infty|L_{k}(t)|e^{-t}\,dt\le\Bigl(\int_{0}^\infty L_{k}^{2}(t)e^{-t}\,dt\Bigr)^{1/2}=1.
\]

An algorithm that observes values of linear functionals is organized like an algorithm in \(\mathcal A_{n}\) of Section~2, but instead of the point \(x_{1}\) and the node selection maps it is given a linear functional \(\lambda_{1}\) on \(W_{2}^\mu\) and maps \(\psi_{i}\), \(i=2,\ldots,n\), from \(\mathbb R^{i-1}\) to the set of linear functionals on \(W_{2}^\mu\). It receives the observations
\[
y_{i}=\lambda_{i}(f)+\eta_{i},\qquad |\eta_{i}|\le\delta,\qquad \lambda_{i}=\psi_{i}(y_{1},\ldots,y_{i-1}),\quad i\ge2.
\]
The stopping rule \(\tau_{i}\), the output maps \(\Phi_{m}\) and the error \(e(A;F_\mu,\delta)\) are the same as in~\eqref{eq:radius}. Denote by \(\mathcal A_{n}^{\mathcal M}\) the set of such algorithms for which \(\lambda_{1}\in\mathcal M\) and all \(\psi_{i}\) take values in \(\mathcal M\). Put
\[
E^{\mathcal M}_{n,\mu,r}(\delta)=\inf_{A\in\mathcal A_{n}^{\mathcal M}}e(A;F_\mu,\delta).
\]

\begin{theorem}\label{lin:thm}
There exist constants \(c,C>0\) depending only on \((\mu,r)\) such that for all \(n\ge1\) and \(\delta\ge0\)
\begin{equation}\label{lin:eq-main}
c\min\{1,n^{-\mu}+\delta^{q}\}\le E^{\mathcal M}_{n,\mu,r}(\delta)\le C\min\{1,n^{-\mu}+\delta^{q}\}.
\end{equation}
The lower bound holds for all algorithms in \(\mathcal A_{n}^{\mathcal M}\), including those with adaptive choice of functionals and data-dependent stopping. In particular, function values are order-optimal among all functionals of the set \(\mathcal M\).
\end{theorem}

Since \(\mathcal M\) contains the Fourier--Laguerre coefficients, the lower bound in~\eqref{lin:eq-main} also applies to algorithms that observe any \(n\) coefficients, each with error at most \(\delta\) (such data are considered, for \(p=\infty\), in~\cite{b1}; for \(r\ge1\) a stronger lower bound is proved for them there, see Remark~\ref{rem:b1}).

We explain the choice of the set \(\mathcal M\). The functionals have to be normalized: if, together with \(\lambda\), the functional \(\omega\lambda\) is admissible for every \(\omega>0\), then the observation \(\omega\lambda(f)\) gives \(\lambda(f)\) with error \(\delta/\omega\), and the smallest recovery error is the same as for exact data~\cite[Exercise~E~2.49]{b25}. We choose the normalization for which function values are admissible with the same error \(\delta\) as in Section~2. For comparison, in~\cite[\S\S\,2--3]{b38} the functionals are normalized in the dual of the Hilbert space of input data, and the output is also measured in a Hilbert space.

The inequality \(|\lambda(f)|\le\|f\|_\infty\) is required only when \(\|f\|_\infty<\infty\), while the functionals themselves must be defined on the whole of \(W_{2}^\mu\), because the class \(F_\mu\) contains, for every \(\mu\), unbounded functions as well. For example, \eqref{ReprLag} and the equalities \(\int_{0}^\infty t^{j}e^{-3t/4}\,dt=j!\,(4/3)^{j+1}\) imply
\[
\langle e^{t/4},L_{k}\rangle=\sum_{j=0}^{k}\binom{k}{j}(-1)^{j}\Bigl(\frac43\Bigr)^{j+1}=\frac43\Bigl(-\frac13\Bigr)^{k},\qquad k\ge0.
\]
These coefficients decay like a geometric progression, so \(\|e^{t/4}\|_{W_{2}^\mu}<\infty\) and \(e^{t/4}/\|e^{t/4}\|_{W_{2}^\mu}\in F_\mu\) for all \(\mu\ge1\).

\subsection{Proof of Theorem~\ref{lin:thm}}

\emph{Upper bound.} In an algorithm \(A\in\mathcal A_{n}\) replace each observation point \(x_{i}\) by the functional \(f\mapsto f(x_{i})\). This gives an algorithm in \(\mathcal A_{n}^{\mathcal M}\) that, for any \(f\) and \(\eta_{i}\), receives the same observations and returns the same output. Hence, by Theorem~\ref{thm:main},
\[
E^{\mathcal M}_{n,\mu,r}(\delta)\le E_{n,\mu,r}(\delta)\le C\min\{1,n^{-\mu}+\delta^{q}\}.
\]

\emph{Idea of the lower bound.} The lower bound is proved as in Section~6, with one difference. A function value does not distinguish from zero a function whose support does not contain the point. Therefore in Section~6.1 it was enough to find, among the \(n+1\) functions \(f_{s_{j}}\), one whose support is free of observation points. A linear functional, for example a Fourier--Laguerre coefficient, can be nonzero on all the functions \(f_{s_{j}}\) at once, and then none of them gives zero data. For this reason, instead of one function we take a linear combination of \(2n\) functions of the form~\eqref{f_x} on which all the observed functionals vanish. Its coefficients are chosen so that the norm of the combination in \(W_{2}^\mu\) is at most one and one of the coefficients is at least \(2^{-1/2}\) (Lemma~\ref{lin:lem-n}). First, as in Lemma~\ref{lem:zero-transcript}, we reduce an adaptive algorithm to the functionals that it chooses for zero data.

\begin{lemma}\label{lin:lem-zero}
Let \(A\) be an algorithm that observes values of linear functionals, \(\lambda_{1}^{0}=\lambda_{1}\), \(\lambda_{i}^{0}=\psi_{i}(0,\ldots,0)\) for \(i\ge2\), and let \(m\) be the smallest \(i<n\) with \(\tau_{i}(0,\ldots,0)=1\), or, if there is no such \(i\), let \(m=n\). If \(g\in F_\mu\) and \(|\lambda_{i}^{0}(g)|\le\delta\) for \(i\le m\), then
\[
e(A;F_\mu,\delta)\ge\|g^{(r)}\|_{Y}.
\]
\end{lemma}

\noindent\textit{The proof} is the same as that of Lemma~\ref{lem:zero-transcript}, with \(g(x_{i}^{0})\) replaced by \(\lambda_{i}^{0}(g)\): with the errors \(\eta_{i}=\mp\lambda_{i}^{0}(g)\), \(i\le m\), for the inputs \(\pm g\), by induction on \(i\), the algorithm chooses the functionals \(\lambda_{i}^{0}\), all observations are zero, and for both inputs the output equals \(\Phi_{m}(0,\ldots,0)\). Only linearity is used: \(\lambda_{i}^{0}(-g)=-\lambda_{i}^{0}(g)\).\hfill\(\square\)

\begin{lemma}\label{lin:lem-n}
Let \(c_*\), \(\phi\), \(u_*\) and \(f_{x}\) be the constant, the function, the point and the functions of Section~6.1, let \(n\ge1\), \(0\le m\le n\), and let \(\lambda_{1},\ldots,\lambda_{m}\) be linear functionals on \(W_{2}^\mu\). There exists a function \(g\in F_\mu\) such that \(\lambda_{l}(g)=0\), \(l=1,\ldots,m\), and
\[
\|g^{(r)}\|_{Y}\ge c_{\rm II}n^{-\mu},\qquad c_{\rm II}=2^{-1/2}6^{-\mu}e^{-1/2}c_*|\phi^{(r)}(u_*)|.
\]
\end{lemma}

The scheme of the proof is due to M.~Z.~Solomyak and V.~M.~Tikhomirov~\cite[pp.~78--80]{b48}: one takes combinations of \(2n\) functions with disjoint supports, and the bound is reduced to the Gelfand width of the unit ball of \(\ell_2^{2n}\) in the metric of \(\ell_\infty^{2n}\). The argument in step (c) is the same as in the proof of S.~B.~Stechkin's formula~\cite[p.~133]{b49} given in~\cite[Theorem~3.3, p.~411]{b46}. A formula for the Gelfand width of an arbitrary ellipsoid in the metric of \(\ell_\infty^N\) was obtained by S.~A.~Smolyak (see~\cite[p.~78]{b48}). Here this scheme is applied to functions of the form~\eqref{f_x}, normalized in the class \(F_\mu\), and to the norm of the derivative in \(Y\).

\noindent\textit{Proof.}
Put
\[
s_{j}=2n+2j,\quad j=0,\ldots,2n-1,\qquad G_{a}=\sum_{j=0}^{2n-1}a_{j}f_{s_{j}},\quad a=(a_{0},\ldots,a_{2n-1})\in\mathbb R^{2n}.
\]
The supports of the functions \(f_{s_{j}}\) of the form~\eqref{f_x} lie in the disjoint intervals \([s_{j},s_{j}+1]\subset[2n,6n-1]\). Let \(\|a\|_{2}\) denote the Euclidean norm of the vector \(a\). We prove three properties of the combinations \(G_{a}\): (a) the norm of \(G_{a}\) in \(W_{2}^\mu\) is at most \(\|a\|_{2}\); (b) the norm of \(G_{a}^{(r)}\) in \(Y\) is at least \(c_{\rm II}2^{1/2}n^{-\mu}|a_{i}|\) for every \(i\); (c) there is a vector \(a\) with \(\|a\|_{2}=1\) and a coordinate \(|a_{i}|\ge2^{-1/2}\) for which all \(\lambda_{l}(G_{a})\) are zero.

(a) The function \(G_{a}\) is infinitely differentiable on \([0,\infty)\) and has compact support, so Lemma~\ref{lem:graph-norm} applies to it. The functions \(\mathcal L^\mu f_{s_{j}}\) vanish outside \([s_{j},s_{j}+1]\) (Section~6.1) and therefore have disjoint supports. Consequently,
\begin{equation}\label{lin:eq-Ga-norm}
\|G_{a}\|_{W_{2}^\mu}^{2}
=\Bigl|\sum_{j}a_{j}\langle f_{s_{j}},1\rangle\Bigr|^{2}+\sum_{j}a_{j}^{2}\|\mathcal L^\mu f_{s_{j}}\|_{L_{2}(e^{-t}dt)}^{2}.
\end{equation}
By Section~6.1, \(\|\mathcal L^\mu f_{x}\|_{L_{2}(e^{-t}dt)}\le C_{\mathcal L}c_*\) and \(|\langle f_{x},1\rangle|\le c_*\|\phi\|_\infty e^{-x/2}\). The numbers \(s_{j}\) are distinct even integers not smaller than \(2\), so by the Cauchy--Schwarz inequality
\[
\Bigl|\sum_{j}a_{j}\langle f_{s_{j}},1\rangle\Bigr|^{2}
\le\|a\|_{2}^{2}\sum_{j}c_*^{2}\|\phi\|_\infty^{2}e^{-s_{j}}
\le c_*^{2}\|\phi\|_\infty^{2}\|a\|_{2}^{2}\sum_{k\ge1}e^{-2k}
\le c_*^{2}\|\phi\|_\infty^{2}\|a\|_{2}^{2}.
\]
Together with~\eqref{lin:eq-Ga-norm} and the choice \(c_*=(\|\phi\|_\infty^{2}+C_{\mathcal L}^{2})^{-1/2}\) this gives
\[
\|G_{a}\|_{W_{2}^\mu}^{2}\le c_*^{2}\bigl(\|\phi\|_\infty^{2}+C_{\mathcal L}^{2}\bigr)\|a\|_{2}^{2}=\|a\|_{2}^{2}.
\]

(b) The point \(t_{i}=s_{i}+u_*\) lies outside the supports of \(f_{s_{j}}\), \(j\ne i\), so \(G_{a}^{(r)}(t_{i})=a_{i}f_{s_{i}}^{(r)}(t_{i})\). The function \(G_{a}^{(r)}\) is continuous and, as in~\eqref{eq:fx-lower}, since \(s_{i}<6n\) and \(u_*<1\),
\[
\|G_{a}^{(r)}\|_{Y}\ge|a_{i}f_{s_{i}}^{(r)}(t_{i})|e^{-t_{i}/2}=|a_{i}|c_*|\phi^{(r)}(u_*)|e^{-u_*/2}s_{i}^{-\mu}\ge|a_{i}|\,e^{-1/2}6^{-\mu}c_*|\phi^{(r)}(u_*)|\,n^{-\mu}.
\]

(c) Each map \(a\mapsto\lambda_{l}(G_{a})=\sum_{j}a_{j}\lambda_{l}(f_{s_{j}})\) is linear. Therefore the set
\[
V=\{a\in\mathbb R^{2n}:\ \lambda_{l}(G_{a})=0,\ l=1,\ldots,m\}
\]
is a subspace of \(\mathbb R^{2n}\) defined by \(m\le n\) linear equations, and its dimension \(k\) is at least \(2n-m\ge n\). Let \(v^{1},\ldots,v^{k}\) be an orthonormal basis of \(V\), and let \(v^{l}_{i}\) be the \(i\)th coordinate of the vector \(v^{l}\). Put
\[
S_{i}=\sum_{l=1}^{k}(v^{l}_{i})^{2},\qquad i=0,\ldots,2n-1.
\]
Since each vector \(v^{l}\) has unit norm,
\[
\sum_{i=0}^{2n-1}S_{i}=\sum_{l=1}^{k}\|v^{l}\|_{2}^{2}=k\ge n,
\]
and since there are \(2n\) terms, there is an index \(i\) with \(S_{i}\ge1/2\). For this \(i\) put
\[
a=S_{i}^{-1/2}\sum_{l=1}^{k}v^{l}_{i}\,v^{l}.
\]
The vector \(a\) lies in \(V\) as a linear combination of basis vectors. By orthonormality \(\|a\|_{2}^{2}=S_{i}^{-1}\sum_{l}(v^{l}_{i})^{2}=1\), and its \(i\)th coordinate equals \(a_{i}=S_{i}^{-1/2}\sum_{l}(v^{l}_{i})^{2}=S_{i}^{1/2}\ge2^{-1/2}\).

For \(g=G_{a}\) with this vector \(a\), by (a), \(\|g\|_{W_{2}^\mu}\le1\), that is, \(g\in F_\mu\); by (c), \(\lambda_{l}(g)=0\) for \(l\le m\); by (b), \(\|g^{(r)}\|_{Y}\ge2^{-1/2}e^{-1/2}6^{-\mu}c_*|\phi^{(r)}(u_*)|\,n^{-\mu}\).\hfill\(\square\)

\emph{Lower bound in~\eqref{lin:eq-main}.} Let \(A\in\mathcal A_{n}^{\mathcal M}\), and let \(\lambda_{1}^{0},\ldots,\lambda_{m}^{0}\), \(m\le n\), be the functionals of Lemma~\ref{lin:lem-zero}. By Lemma~\ref{lin:lem-n} there is \(g\in F_\mu\) with \(\lambda_{i}^{0}(g)=0\), \(i\le m\), and \(\|g^{(r)}\|_{Y}\ge c_{\rm II}n^{-\mu}\). The condition of Lemma~\ref{lin:lem-zero} is satisfied for every \(\delta\ge0\), and the lemma gives \(e(A;F_\mu,\delta)\ge\|g^{(r)}\|_{Y}\ge c_{\rm II}n^{-\mu}\). The right-hand side does not depend on \(A\). Therefore, passing to the infimum over \(A\in\mathcal A_{n}^{\mathcal M}\), we obtain \(E^{\mathcal M}_{n,\mu,r}(\delta)\ge c_{\rm II}n^{-\mu}\) for all \(\delta\ge0\). The normalization of the functionals is not used here.

Now let \(\delta_{0}\) be the number of Section~6.2, \(\delta>0\), \(\delta'=\min\{\delta,\delta_{0}\}\), and let \(g(t)=a\phi(t/h)\) be the function of Section~6.2 with \(a=\delta'/M_\phi\). By Section~6.2,
\[
g\in F_\mu,\qquad \|g\|_\infty\le\delta',\qquad \|g^{(r)}\|_{Y}\gtrsim\delta'^{\,q}.
\]
The functionals \(\lambda_{i}^{0}\) belong to \(\mathcal M\), so \(|\lambda_{i}^{0}(g)|\le\|g\|_\infty\le\delta\), and by Lemma~\ref{lin:lem-zero} \(e(A;F_\mu,\delta)\ge\|g^{(r)}\|_{Y}\gtrsim\min\{\delta,\delta_{0}\}^{q}\). Passing to the infimum over \(A\), we obtain \(E^{\mathcal M}_{n,\mu,r}(\delta)\gtrsim\min\{\delta,\delta_{0}\}^{q}\). Only here is the normalization of the functionals used. Together with the first bound this gives
\[
E^{\mathcal M}_{n,\mu,r}(\delta)\gtrsim\max\{n^{-\mu},\min\{\delta,\delta_{0}\}^{q}\},\qquad\delta>0,
\]
and the lower bound in~\eqref{lin:eq-main} follows as at the end of Section~6.2. For \(\delta=0\) the first bound is sufficient.\hfill\(\square\)

\begin{remark}\label{rem:derivative-values}
Suppose that the values observed are those of the derivative and not of the function $f$ itself: \(y_{i}=f^{(r)}(x_{i})+\eta_{i}\) or \(y_{i}=e^{-x_{i}/2}f^{(r)}(x_{i})+\eta_{i}\), \(|\eta_{i}|\le\delta\), while the error of recovering \(f^{(r)}\) is still measured in~\(Y\). Then it is not difficult to show that the minimal error is of order
\[
\min\{1,n^{-\mu}+\delta\},
\]
that is, the exponent of \(\delta\) equals one for every \(r\). The minimal error is of the same order if any linear functionals \(\lambda\) with \(|\lambda(f)|\le\|f\|_{W_{2}^\mu}\) may be chosen for observation; the functionals \(e^{-x/2}f^{(r)}(x)/C_{S}\), where \(C_{S}\) is the norm of the operator of Lemma~\ref{lem:boundedness}, belong to this class. In essence this is the summation problem for the derivative: from the values of the function \(g=f^{(r)}\) one recovers \(g\) itself; for \(r=0\) and observed values \(f(x_{i})\) it coincides with the problem of Theorem~\ref{thm:main}, in which then \(q=1\); when the weighted values \(e^{-x_{i}/2}f(x_{i})\) are observed, the order of the error is the same.

If \(C_{*}^{\mu}n^{-\mu}+\delta\le1\), the upper bound is given by the grid of the algorithm \(A_{n,\delta}\) built from \(\varepsilon=C_{*}^{\mu}n^{-\mu}\), if in~\eqref{eq:output} one replaces \(h_{j}^{-r}\ell_{i}^{(r)}\) by \(\ell_{i}\) (for \(t>R\) the output is again zero). Otherwise the bound is given by the zero output. The interpolation error is estimated as in Lemma~\ref{lem:interpolation}, by means of~(\ref{est1}) with \(j=r\). If the values \(e^{-x/2}f^{(r)}(x)\) or \(e^{-x/2}f^{(r)}(x)/C_{S}\) are observed, then the data \(y_{j,i}\) are first multiplied by \(e^{x_{j,i}/2}\) or by \(C_{S}e^{x_{j,i}/2}\), respectively.
The lower bound \(n^{-\mu}\) follows from Lemmas~\ref{lin:lem-zero} and~\ref{lin:lem-n}, which hold for arbitrary linear functionals. The lower bound \(\min\{1,\delta\}\), up to a constant, is a special case of the general bound~\cite[Lemma~2.15]{b25} for errors bounded in the uniform norm; it is obtained with a function proportional to \(t^{r}\), whose \(r\)th derivative is constant. In the sense of Remark~\ref{rem:summation} this problem is well-posed.
\end{remark}

\submissiontrue
\section*{Declaration of generative AI and AI-assisted technologies in the manuscript preparation process}

During the preparation of this work the authors used Claude Code (Anthropic), Codex (OpenAI) and LemmaTrace, a human-directed framework for long-term AI-assisted mathematical research developed by one of the authors (Y. A. Volynets), to assist with literature searches and source verification, the development and checking of proofs, Lean formalization, the editing of the manuscript and its translation into English, and the writing and revision of the Python code for the numerical experiment and its figures. After using these tools, the authors reviewed and edited the content as needed and take full responsibility for the content of the published article.

\end{document}